\documentclass[11pt,a4paper]{article}
\usepackage[T1]{fontenc}
\usepackage[utf8]{inputenc}
\usepackage{lmodern}
\usepackage[margin=26mm]{geometry}
\usepackage{amsmath}
\usepackage{amssymb,amsthm,mathtools,abstract}
\usepackage{microtype}
\usepackage[colorlinks=true,linkcolor=blue,citecolor=blue,urlcolor=blue]{hyperref}
\allowdisplaybreaks
\numberwithin{equation}{section}
\newtheorem{theorem}{Theorem}[section]
\newtheorem{proposition}[theorem]{Proposition}
\newtheorem{lemma}[theorem]{Lemma}
\newtheorem{corollary}[theorem]{Corollary}

\newcommand{\Addresses}{{
  \medskip
  \footnotesize

  Xuanyu Huang, \textsc{Mathematical Science Research Center, Chongqing University of Technology, Chongqing, 400054, China}\par\nopagebreak
  \textit{E-mail address}: \texttt{Hxuanyu98@gmail.com}

  \smallskip

  Kefeng Liu, \textsc{Mathematical Science Research Center, Chongqing University of Technology, Chongqing, 400054, China}\par\nopagebreak
  \textit{E-mail address}: \texttt{kefengliu@cqut.edu.cn}

  \smallskip

  Hao Xu, \textsc{Mathematical Science Research Center, Chongqing University of Technology, Chongqing, 400054, China}\par\nopagebreak
  \textit{E-mail address}: \texttt{haoxu@cqut.edu.cn}

\smallskip

Yanhui Zhi,\textsc{Mathematical Science Research Center, Chongqing University of Technology, Chongqing, 400054, China}\par\nopagebreak
  \textit{E-mail address}: \texttt{zhiyh@cqut.edu.cn}
}}

\title{Lorentzian polynomiality and a local limit theorem for super intersection numbers}
\author{Xuanyu Huang \qquad Kefeng Liu \qquad Hao Xu \qquad Yanhui Zhi}
\date{}
\makeatletter
\providecommand{\MT@suspend@tagging}{}
\makeatother
\begin{document}
\maketitle
\begin{abstract}
Hashemi~\cite{H} proved that the exponential generating polynomials for mixed intersections of $\psi$-, $\kappa$- and $\lambda$-classes on the moduli space of stable curves are Lorentzian, thereby settling the balancing conjecture of Liu and Xu.
We generalize Hashemi's work to super intersection numbers and prove the corresponding balancing inequalities.
\end{abstract}

{\footnotesize\tableofcontents}

\section{Main results}\label{sec:main}
Following Hashemi~\cite{H}, we transfer one unit of degree at a time between two insertions of super intersection numbers. When is the resulting sequence strictly log-concave? How far from an endpoint does its maximum occur?

Sections~\ref{sec:spin}--\ref{sec:strict} answer the first question using spin curves with Neveu--Schwarz markings and the normalization $\Theta_{1,1}=3\psi_1$. Sections~\ref{sec:ilw}--\ref{sec:fourier} answer the second for one-point Hodge integrals. The asymptotic argument uses nonnegativity and is independent of strictness.

\subsection{From mixed volumes to Lorentzian polynomials}
One source of the quadratic inequality behind our argument is the theory of mixed volumes. In the 1930s Aleksandrov and Fenchel showed that in dimension $d\ge2$, with the last $d-2$ convex bodies fixed, the mixed volume $V$ satisfies
\[
 V(A,B)^2\ge V(A,A)V(B,B).
\]
Here $V(A,B)$ denotes the mixed volume with $A,B$ in the first two positions~\cite[Section~7.3]{Schneider}. In the 1970s Khovanskii and Teissier developed the corresponding inequalities for intersection numbers of nef divisors~\cite[Section~1.6]{Laz}. On a smooth projective variety one sees their source by taking the fixed divisors to be very ample. Cutting by general members reduces the question to the Hodge index theorem on a surface. Approximation gives the nef case. This argument also explains a difficulty with equality. A negative eigenvalue can tend to zero in the limit.

The same signature condition became a powerful tool in combinatorics. In 2012 Huh and Katz used intersection theory to prove log-concavity for the coefficients, in absolute value, of the characteristic polynomial of a representable matroid~\cite{HK}. In 2018 Adiprasito, Huh and Katz established the Hodge--Riemann relations for the Chow ring of an arbitrary matroid~\cite{AHK}. A parallel approach grew out of the strong log-concavity introduced in 2009 by Gurvits~\cite{Gur}. It requires log-concavity on the positive orthant after any sequence of coordinate derivatives, allowing zero derivatives. Anari, Oveis Gharan and Vinzant introduced complete log-concavity by allowing all nonnegative directions~\cite{AOV}.

Br\"and\'en and Huh introduced Lorentzian polynomials in 2019. Their 2020 paper~\cite[Theorems~2.25, 2.30, 4.1 and 4.6]{BH} proved that for homogeneous polynomials with nonnegative coefficients the two notions of log-concavity above coincide with Lorentzianity. They also showed that volume polynomials of convex bodies and of nef divisors are Lorentzian. The name records the signature of a nondegenerate quadratic form with one positive direction. Concretely, in degree $d\ge2$ the Lorentzian condition asks for $M$-convex support and at most one positive eigenvalue in the Hessian of every partial derivative of order $d-2$. Here $M$-convexity means that for any two support vectors $\alpha,\beta$ and any $i$ with $\alpha_i>\beta_i$, some $j$ with $\alpha_j<\beta_j$ allows both exchanges
\[
 \alpha-\epsilon_i+\epsilon_j,\qquad \beta+\epsilon_i-\epsilon_j
\]
to remain in the support, where $\epsilon_i$ denotes the $i$th coordinate vector.

\paragraph{Hashemi's contribution.}
We owe a deep intellectual debt to Hashemi, whose paper~\cite{H} inspired both parts of this work. One of its most elegant ideas is to give each $\kappa$ and Hodge factor its own variable. A single volume polynomial then controls how intersection numbers change as one transfers degree between any two insertions, even those of different kinds. Hashemi calls the resulting sequence a \emph{tautological seesaw}. For ordinary intersections, Theorems~A--C and Corollary~D of~\cite{H} establish Lorentzianity, determine the exact support, characterize strictness in the absence of Hodge factors and prove the balancing conjecture of Liu and Xu.

Equally striking is Hashemi's observation that the location of the largest one-point Hodge integral leads to a question about gaps between primes. Using the Hodge series of Faber and Pandharipande~\cite{FPH}, Hashemi proves a central limit theorem and identifies the precise prime-gap estimate equivalent to the prime steps conjecture~\cite[Theorem~E, Conjecture~7.5 and Proposition~7.6]{H}.

\paragraph{The extension to super intersections.}
Our work is a substantial generalization of Hashemi's approach. On the geometric side, we prove nefness of the dual spin cohomology bundle and show that the two spin parities contribute equally to the mixed intersections. This allows us to carry out Hashemi's volume construction on a single spin component. Restriction to a genus-two tail then lets us distinguish the Hodge directions and prove strict Lorentzianity with arbitrarily many independently varying Hodge indices.

On the analytic side, we derive a recurrence from the intermediate long wave hierarchy and use it to prove a Gaussian local limit theorem. The typical number of steps grows like $\sqrt{2g-1}$, compared with $\log(2g)$ in Hashemi's setting. The local estimate quantifies the loss in the maximum when only prime steps are allowed.

\subsection{Mixed intersections}
Work over $\mathbb{C}$. Fix $g\ge1$, $2g-2+n>0$, and $r,\ell\ge0$ with $m=n+r+\ell\ge1$. Write $d=g-1$. For the morphism $\pi$ forgetting the last marking, let $\kappa_a=\pi_*(\psi_{n+1}^{a+1})$. Put $\lambda_j=c_j(\mathbb{E})$ for the Hodge bundle $\mathbb{E}$. In particular, $\kappa_0=2g-2+n$ and $\lambda_0=1$. For nonnegative multi-indices of lengths $n,r,\ell$ define
\begin{align}
 I_{g,n}(\mathbf{e},\mathbf{a},\mathbf{j})
 &=\int_{\overline{\mathcal{M}}_{g,n}}\Theta_{g,n}\prod_{i=1}^n\psi_i^{e_i}
     \prod_{u=1}^r\kappa_{a_u}\prod_{v=1}^{\ell}\lambda_{j_v},\label{eq:I}\\
 \mathcal{F}_{g,n}^{r,\ell}(\mathbf{x},\mathbf{y},\mathbf{z})
 &=\sum_{|\mathbf{e}|+|\mathbf{a}|+|\mathbf{j}|=d} I_{g,n}(\mathbf{e},\mathbf{a},\mathbf{j})
 \frac{\mathbf{x}^{\mathbf{e}}\mathbf{y}^{\mathbf{a}}\mathbf{z}^{\mathbf{j}}}{\mathbf{e}!\,\mathbf{a}!\,\mathbf{j}!},\label{eq:F}
\end{align}
where $\Theta_{g,n}$, abbreviated to $\Theta_n$ for fixed $g$, is the Norbury class on $\overline{\mathcal{M}}_{g,n}$ defined in~\cite[Definition~2.8]{N} (see also~\cite[Section~2]{P}). The degree constraint follows from $\operatorname{codim}_{\mathbb{C}}\Theta_{g,n}=2g-2+n$. Each factor, including a factor of index zero, has its own variable. Write $\mathbf{t}=(\mathbf{x},\mathbf{y},\mathbf{z})$ and $\alpha=(\mathbf{e},\mathbf{a},\mathbf{j})$ in the same order. We abbreviate $I_{g,n}(\mathbf{e},\mathbf{a},\mathbf{j})$ to $I(\alpha)$ and denote the $i$th standard basis vector by $\epsilon_i$.

\begin{theorem}\label{thm:strict}
Every coefficient in~\eqref{eq:F} is positive and $\mathcal{F}_{g,n}^{r,\ell}$ is strictly Lorentzian. More explicitly, if $g\ge3$ and $\boldsymbol{\beta}\in\mathbb{Z}_{\ge0}^m$ satisfies $|\boldsymbol{\beta}|=g-3$, then
\begin{equation}\label{eq:hessian}
 H_{\boldsymbol{\beta}}=\operatorname{Hess}(\partial^{\boldsymbol{\beta}}\mathcal{F}_{g,n}^{r,\ell})
 =\big(I(\boldsymbol{\beta}+\epsilon_i+\epsilon_j)\big)_{1\le i,j\le m}
\end{equation}
has one positive and $m-1$ negative eigenvalues. In degrees zero and one we use the positive-coefficient convention.
\end{theorem}

To verify~\eqref{eq:hessian}, write $\partial^{\boldsymbol{\beta}}=\prod_{k=1}^m(\partial/\partial t_k)^{\beta_k}$.
Since $|\boldsymbol{\beta}|=d-2$, this operator leaves two degrees to distribute among the variables.
Using $\frac{\partial}{\partial t_k}(t_k^a/a!)=t_k^{a-1}/(a-1)!$ for $a\ge1$ in~\eqref{eq:F}, we obtain
\[
 \partial^{\boldsymbol{\beta}}\mathcal{F}_{g,n}^{r,\ell}(\mathbf{t})
 =\frac12\sum_{i=1}^m I(\boldsymbol{\beta}+2\epsilon_i)t_i^2
  +\sum_{1\le i<j\le m} I(\boldsymbol{\beta}+\epsilon_i+\epsilon_j)t_it_j.
\]
For $i\ne j$, the mixed derivative $\partial_{t_i}\partial_{t_j}$ selects the coefficient of $t_it_j$.
For $i=j$, differentiating $t_i^2$ twice cancels the factor $1/2$.
Thus each Hessian entry is the unnormalized intersection number obtained by increasing indices $i$ and $j$ by one, or a single index by two on the diagonal.
Together with positivity of all coefficients, the asserted signature $(1,m-1)$ for every such Hessian is the criterion for strict Lorentzianity~\cite{BH}.

Fix all but two entries of $\alpha$ and write $A_t$ for the integral~\eqref{eq:I} when the two entries are $t$ and $b-t$. Theorem~\ref{thm:strict} implies
\begin{equation}\label{eq:slice}
 A_t^2>A_{t-1}A_{t+1}\qquad(0<t<b).
\end{equation}
When the two entries belong to the same family, $A_t=A_{b-t}$. In Section~\ref{subsec:balance} we prove~\eqref{eq:slice} and use this symmetry to deduce the three balancing inequalities of Corollary~\ref{cor:balance}.

\subsection{The one-point distribution}
The one-point slice with one Hodge factor uses ordinary coefficients. Set
\begin{equation}\label{eq:one}
 c_{g,k}=\int_{\overline{\mathcal{M}}_{g,1}}\Theta_{g,1}\psi_1^k\lambda_{g-1-k},
 \qquad P_g(u)=\sum_{k=0}^{g-1}c_{g,k}u^k,\qquad
 \Pr(K_g=k)=\frac{c_{g,k}}{P_g(1)}.
\end{equation}
Starting at $\lambda_{g-1}$, each step decreases the Hodge index by one and increases the exponent of $\psi_1$ by one. In this part of the paper let $N=2g-1$, $h=\sqrt N$, and $s=\sqrt{h/2}$. Write $\gamma$ for Euler's constant.

\begin{theorem}\label{thm:local}
As $g\to\infty$, the mean and variance satisfy
\begin{align}
 \mu_g=\mathbb{E} K_g&=h+\tfrac12\log N+\gamma-\tfrac74+o(1),\label{eq:mean}\\
 \sigma_g^2=\operatorname{Var}(K_g)&=\tfrac12h+\tfrac12\log N+\tfrac12+\gamma-\tfrac{\pi^2}{6}+o(1).\label{eq:variance}
\end{align}
The variable $(K_g-\mu_g)/\sigma_g$ converges in distribution to the standard normal law. Extending the probabilities by zero outside their support, one has
\begin{equation}\label{eq:llt}
 \sup_{k\in\mathbb{Z}}\left|s\,\Pr(K_g=k)
   -\frac{1}{\sqrt{2\pi}}\exp\left(-\frac{(k-h)^2}{h}\right)\right|\longrightarrow0 .
\end{equation}
For every fixed integer $k\ge0$ one has
\begin{equation}\label{eq:fixed}
 c_{g,k}\sim c_{g,0}\frac{N^k}{k!(k+1)!},
 \qquad
 P_g(1)\sim \frac{(N-1)!}{(2\pi)^N}\frac{N^{3/4}}{\pi^{3/2}}e^{2\sqrt N-1/2}.
\end{equation}
\end{theorem}

Let $\mathcal{P}$ denote the primes and $\Delta(x)=\min_{p\in\mathcal{P}}|x-p|$. For $g\ge3$ put
\[
 R_g=\frac{\max_{p\in\mathcal{P},\ p\le g-1}c_{g,p}}{\max_{0\le k\le g-1}c_{g,k}} .
\]
\begin{corollary}\label{cor:prime}
Every index attaining the unrestricted maximum is $h+o(\sqrt h)$, and
\begin{equation}\label{eq:prime}
 R_g=\exp(-\Delta(h)^2/h)+o(1).
\end{equation}
If $p_j$ is the $j$th prime and $L_*=\limsup_j(p_{j+1}-p_j)/\sqrt{p_j}$, then
\[
 \limsup_g R_g=1,\qquad \liminf_g R_g=e^{-L_*^2/4},
\]
where the last expression is zero for $L_*=+\infty$. In particular $R_g\to1$ if and only if consecutive primes $p<q$ satisfy $q-p=o(\sqrt p)$.
\end{corollary}

Hashemi~\cite[Conjecture~7.5 and Proposition~7.6]{H} showed that the prime steps conjecture for ordinary one-point Hodge integrals is equivalent to the same prime-gap estimate. Thus Corollary~\ref{cor:prime} shows that Hashemi's conjecture and its super analogue $R_g\to1$ are equivalent. Both remain open.

\

\noindent{\bf Disclosure of AI assistance.}
GPT was used as an assistive tool for literature search
and proof development.
The authors take full responsibility for all content of this paper.

\section{Spin curves and the two parity components}\label{sec:spin}
\subsection{A nef bundle on the spin stack}
We use the conventions of Norbury~\cite[Section 2]{N}. Write $p\colon\mathcal{S}_{g,n}\to\overline{\mathcal{M}}_{g,n}$ for the compactified spin stack, $f\colon\mathcal{C}\to\mathcal{S}_{g,n}$ for the universal twisted curve and $\mathcal{L}^2=\omega_f^{\log}$ for the spin root. Put
\[
 V=(R^1 f_*\mathcal{L}^{-1})^\vee,\qquad R=2g-2+n,\qquad K=2^{g-1+n}.
\]
Here and below unqualified markings are of Neveu--Schwarz (NS) type. At an NS marking the stabilizer $\mu_2$ acts on the root by the nontrivial character. At a Ramond marking it acts trivially. These are also the two possible characters at a node. Each component of a stable fiber has positive log canonical degree. Hence $f_*\mathcal{L}^{-1}=0$ and formation of $R^1 f_*\mathcal{L}^{-1}$ commutes with base change. For all NS markings $V$ has rank $R$, and $\Theta_{g,n}=Kp_*c_R(V)$ since $R\equiv n\bmod 2$.

\begin{lemma}\label{lem:nef}
The bundle $V$ is nef. The assertion also holds for the marking types arising upon normalization at nodes.
\end{lemma}
\begin{proof}
Pull the family back to a smooth connected projective curve $B$. Suppose first that its general fiber is smooth. The relative log canonical bundle on the twisted family is pulled back from the coarse stable family, where it is nef by~\cite[Theorem 0.4]{Keel}. Thus $\mathcal{L}$ is nef. For a line bundle $A$ of positive degree on $B$, the bundle $D=\mathcal{L}\otimes f^*A$ is nef and big, since
\[
 c_1(D)^2=c_1(\mathcal{L})^2+2\deg(A)\deg(\mathcal{L}|_{\mathcal{C}_\eta})>0.
\]
The total stack is normal, as the local charts at nodes have equation $xy=t^e$. Take a finite surjective cover by a normal projective surface $S$ and resolve it by $\widetilde S\to S$. For the cover one may use~\cite[Tag 04V1]{Stacks}, normalize a dominating component and use finiteness over the projective coarse surface. In characteristic zero the normalized trace splits the structure sheaf inclusion, as may be checked on normal \'etale charts. Trace and the low-degree Leray sequence give injections
\[
 H^1(\mathcal{C},D^{-1})\hookrightarrow H^1(S,D^{-1})
 \hookrightarrow H^1(\widetilde S,D^{-1})=0,
\]
where pullbacks are understood. The vanishing follows by Serre duality and Kawamata--Viehweg vanishing. Thus $H^0(B,V^\vee\otimes A^{-1})=0$ by Leray. A negative line quotient $Q$ would contradict this for $A=Q^\vee$. This argument applies after every finite cover of $B$ by a smooth projective curve, since formation of $V$ commutes with base change. The quotient criterion for nefness therefore applies.

If the generic curve is nodal, pass to a finite cover of $B$ labeling the persistent nodes and their branches. More precisely one lifts the generic point to the proper gluing stack for its dual graph and extends over the normalized base. Partial normalization gives generically smooth vertex families with the branches as additional markings. The log dualizing line pulls back to the log dualizing line with these markings, so their roots satisfy the same spin condition. The normalization sequence and invariants under the node stabilizers give
\[
 0\longrightarrow\bigoplus_v V_v\longrightarrow V|_B
       \longrightarrow\bigoplus_{e\ {\rm Ramond}}T_e\longrightarrow0.
\]
Only trivial characters contribute to the last term. Each $T_e^2$ is trivialized by the log residue, after ordering the branches. Nefness is preserved by extension and detected after a finite base change.
\end{proof}

\subsection{The signed pushforward}
Let $P_i$ denote the twisted marked divisors and $\rho$ the map to the
coarse family $C$. Put
\[
 T=\mathcal{L}\Bigl(-\sum_iP_i\Bigr),\qquad
 T^2=\rho^*\omega_{C/\mathcal{S}_{g,n}}
     =\omega_f\Bigl(-\sum_iP_i\Bigr).
\]
Indeed $2P_i$ is pulled back from the coarse marking, and at a balanced
node the logarithmic differential on each branch pulls back to a
nonzero multiple of the logarithmic differential. The marking
stabilizers act trivially on $T$. On smooth curves $T$ therefore descends
to the ordinary theta characteristic. We take the sign $(-1)^{h^0(T)}$.

Here is a direct check that this sign is locally constant up to the
boundary. Adding $\sum_iP_i$ to $T$ does not change its sections, since
each quotient at a marking has nontrivial character. Duality gives
$\chi(T)=0$. Locally in the \'etale topology choose a divisor $D$ of $s$
disjoint smooth unmarked sections, with enough points on every component
of the given fiber that $H^0(T(-D))=H^1(T(D))=0$. The vanishings persist
nearby. On the rank-$2s$ bundle $f_*(T(D)/T(-D))$, the sum of residues
of products pairs the polar and constant terms at each section. The pairing is symmetric and nondegenerate, as one sees in a local frame whose square is the coordinate differential. The two rank-$s$ subbundles
\[
 f_*T(D),\qquad f_*\bigl(T/T(-D)\bigr)
\]
are maximal isotropic by the residue theorem and regularity, respectively. Indeed $h^0(T(D))=s$ by the vanishings and $\chi(T)=0$, and the kernel of restriction to the quotient is $H^0(T(-D))=0$.
Their fiberwise intersection is $H^0(T)$. For two maximal isotropic
subspaces of a nonsingular symmetric space the parity of the intersection
dimension is locally constant. Indeed, in a local hyperbolic frame fixing
the first subspace, take the second at the reference point to be spanned
by $e_1,\ldots,e_k,f_{k+1},\ldots,f_s$, with the first spanned by all
$e_i$. Nearby the second is the graph of a skew-symmetric matrix over
this span into its complementary isotropic span. The intersection has
dimension $k$ minus the rank of the leading $k\times k$ block. That rank
is even by skew-symmetry, proving the claim.

For $g\ge1$ write $\mathcal{S}^\pm$ for the even and odd components
\cite{Cor,N}. With $p_\pm$ the restricted projections, put
\[
 \Theta^\pm=Kp_{\pm*}c_R(V|_{\mathcal{S}^\pm}),\qquad
 \Xi=\Theta^+-\Theta^-,\qquad \Theta=\Theta^++\Theta^-.
\]
For stable genus-zero targets put $\Xi_{0,n}=0$, since $2g-2+n=n-2>\dim\overline{\mathcal{M}}_{0,n}$ there.

\begin{proposition}\label{prop:parity}
For every homogeneous polynomial $P$ of codimension $g-1$ in the $\psi,\kappa,\lambda$ classes one has
\begin{equation}\label{eq:equal}
 \int_{\overline{\mathcal{M}}_{g,n}}\Theta P
 =2\int_{\overline{\mathcal{M}}_{g,n}}\Theta^+ P
 =2\int_{\overline{\mathcal{M}}_{g,n}}\Theta^- P .
\end{equation}
\end{proposition}
\begin{proof}
For the usual forgetful and clutching morphisms between stable moduli spaces we claim
\begin{align}
 \Xi_{g,n+1}&=\psi_{n+1}\pi^*\Xi_{g,n},\label{eq:forget}\\
 \xi_{\rm irr}^*\Xi_{g,n}&=\Xi_{g-1,n+2},&
 \xi_{\rm sep}^*\Xi_{g,n}&=\Xi_{g_1,|I|+1}\boxtimes\Xi_{g_2,|J|+1}.\label{eq:glue}
\end{align}
In the last formula $I\sqcup J$ is the set of markings and $g_1+g_2=g$. Forgetting an NS marking preserves the sign on the smooth locus, hence on its closure. Generically the spin space with the new marking maps with degree one to the pullback of the old spin space, since the coarse theta characteristic determines the root at the new marking. By~\cite[Lemma~2.7]{N}, after dualizing, the extra top Chern factor is $\psi_{n+1}/2$. Flat base change and the projection formula give~\eqref{eq:forget}, since $K$ doubles.

At a Ramond node the torsion line quotient in Lemma~\ref{lem:nef}
annihilates the top Chern class rationally. At an NS node the bundle
splits over the normalization. For $T$, too, there is no invariant gluing
fiber. To pass from its pullback to the corresponding root on the
normalization one subtracts the two new markings. This does not change
sections because the fibers of the pulled-back $T$ there have nontrivial
character. Hence the sign is the product of the vertex signs at a
separating node and is unchanged at a nonseparating node. It is
independent of the gluing identification, so the push-pull calculation
of~\cite[Lemma 2.6 and Proposition 2.10]{N} applies with these signs.
The factor of two on the NS boundary is absorbed by
$2K_{g,n}=K_{g-1,n+2}=K_{g_1,|I|+1}K_{g_2,|J|+1}$.
This proves~\eqref{eq:glue}.

\medskip
\noindent\emph{The initial value.}
Every stable coarse curve of type $(1,1)$ is integral, either smooth
or irreducible nodal. Its dualizing sheaf is trivial by evaluation,
so on the odd component $T^2=f^*\mathbb{E}$. On every smooth odd fiber
$T$ is trivial, and upper semicontinuity gives $h^0(T)\ge1$ throughout.
A nonzero section has nonzero constant square after trivializing the
Hodge line on the base point. Thus it is nowhere zero and $h^0(T)=1$.
By base change $M=f_*T$ is a line bundle, $f^*M=T$ by evaluation and
$M^2=\mathbb{E}$. Since $2P_1$ comes from a degree-one coarse marking,
Riemann--Roch and base change give $f_*\mathcal{O}(2P_1)=\mathcal{O}$.
Consequently
\[
 V=f_*(\omega_f\otimes\mathcal{L})=\mathbb{E}\otimes M .
\]
There is one odd root on a smooth pointed elliptic curve, with relative
automorphism group $\mu_2$, so the odd component has stack degree $1/2$.
Using the evaluation isomorphism $\mathbb{E}\simeq\mathcal{L}_1$ with the coarse cotangent line, we find $\Theta^-_{1,1}=2\cdot\tfrac12\cdot\tfrac32\lambda_1
=\tfrac32\psi_1$. By~\cite[Proposition 2.9]{N},
$\Theta_{1,1}=3\psi_1$, giving $\Xi_{1,1}=0$ and then $\Xi_{1,n}=0$
by~\eqref{eq:forget}.

\medskip
\noindent\emph{Reduction to the boundary.}
For $g\ge2$ push the markings down one at a time using~\eqref{eq:forget}. The extra $\psi_{n+1}$ annihilates the correction to each old cotangent class because its restriction to the three-pointed rational tail is zero. Use $\kappa_a^{(n+1)}=\pi^*\kappa_a^{(n)}+\psi_{n+1}^a$, where the superscript counts markings. The Hodge bundle pulls back, and each remaining power $\psi_{n+1}^{a+1}$ pushes forward to $\kappa_a^{(n)}$. It remains to pair $\Xi_g$ with a polynomial of codimension $g-1$ in $\kappa,\lambda$. Mumford's formula~\cite{Mum} and Newton identities replace it by a $\kappa$ polynomial modulo decorated boundary classes. For $n=0$ the threshold in~\cite[Proposition~2]{FP} is $g-1$. Thus the remaining $\kappa$ polynomial is also a sum of pushforwards of tautological classes from the boundary. Expand these classes in decorated stable graphs. Apply~\eqref{eq:glue} at every edge. A genus-zero vertex contributes zero by dimension. In the remaining graphs all genera are smaller than $g$, and only complementary degrees on each vertex contribute. Induction gives $\int\Xi P=0$, as in the reconstruction argument of~\cite[Proposition 3.2]{N}.
\end{proof}

\section{A volume representation and the Hessian kernel}\label{sec:volume}
\subsection{Realizing the three families of variables}
We adapt Hashemi's construction~\cite[Lemmas~3.1--3.3]{H}. A key point here is to work on one irreducible component. Proposition~\ref{prop:parity} allows us to recover the full polynomial there without assuming that addition preserves Lorentzianity.

Fix either parity $\sigma$. Let $Y$ be a smooth irreducible projective generically finite cover of degree $e$ of
\[
 X^\sigma=\mathcal{S}^\sigma_{g,n}\times_{\overline{\mathcal{M}}_{g,n}}\overline{\mathcal{M}}_{g,n+r}.
\]
Each parity component is irreducible~\cite{Cor}. The forgetful map is a composite of flat universal curves with geometrically irreducible generic fiber. Thus the component dominating the spin space carries the fundamental cycle. Take a dominating component of a finite scheme cover~\cite[Tag 04V1]{Stacks} and take a projective resolution. Before resolution the covering scheme is projective, since its map to the projective coarse space of $\overline{\mathcal{M}}_{g,n+r}$ is proper and quasi-finite. Indeed there are only finitely many spin structures up to isomorphism over each stabilized curve. On $Y$ take the original $\psi_i$ from $\overline{\mathcal{M}}_{g,n}$ and, for each extra marking $u$, take $\widetilde\psi_u$ from the space retaining just that point in addition to the original $n$. All these divisors are nef~\cite[Section~4]{LX}. For $r>0$ the map from $\overline{\mathcal{M}}_{g,n+r}$ to the $r$-fold fiber product of the universal curve over $\overline{\mathcal{M}}_{g,n}$, retaining one extra marking in each factor, is proper and birational. It is an isomorphism over the locus of distinct points on smooth curves. On that fiber product, repeated flat base change and the projection formula give the product of the individual pushforwards. Pulling the integrand back along the birational map therefore gives
\begin{equation}\label{eq:kappa}
 \pi_*\prod_{u=1}^r\widetilde\psi_u^{\,a_u+1}=\prod_{u=1}^r\kappa_{a_u}
 \qquad(\pi\colon\overline{\mathcal{M}}_{g,n+r}\longrightarrow\overline{\mathcal{M}}_{g,n}).
\end{equation}
Retaining all the extra points when defining each cotangent class would introduce diagonal terms.

Let $Z$ be the fiber product over $Y$ of $\ell$ copies of the bundle of one-dimensional quotients $\mathbb{P}(\mathbb{E})$. Write $\zeta_v$ for the corresponding tautological quotient classes. They are nef by semipositivity of the Hodge bundle~\cite[Section~4.2]{LX}. For a single projection $\varpi$ the projective bundle formula and $c(\mathbb{E})c(\mathbb{E}^\vee)=1$ give
\begin{equation}\label{eq:push}
 \varpi_*(\zeta_v^{\,d+j})=[c(\mathbb{E}^\vee)^{-1}]_j=\lambda_j .
\end{equation}
Write $L=(\psi_i,\widetilde\psi_u,\zeta_v)$, $\mathbf{t}=(\mathbf{x},\mathbf{y},\mathbf{z})$ and $W=c_R(V)\prod_u\widetilde\psi_u\prod_v\zeta_v^d$. Since $\dim Z-\operatorname{codim} W=d$, the projection formula and Proposition~\ref{prop:parity} gives, on either component,
\begin{equation}\label{eq:volume}
 \boxed{\displaystyle \mathcal{F}_{g,n}^{r,\ell}(\mathbf{t})=\frac{2K}{e\,d!}\int_Z W\left(\sum_{i=1}^m t_iL_i\right)^d .}
\end{equation}
By Lemma~\ref{lem:nef} the fixed class is a product of top Chern classes of nef bundles. By~\cite[Example~6.6(a) and Corollaries~5.23 and~6.17(a)]{LuZ}, in the form of~\cite[Proposition~8.1]{H}, this weighted volume polynomial is Lorentzian or zero. Applying nonnegativity separately on the two components before using~\eqref{eq:equal} already proves $I(\alpha)\ge0$.

\begin{lemma}\label{lem:positive}
All the integrals occurring in~\eqref{eq:F} are strictly positive.
\end{lemma}
\begin{proof}
For $g=1$ the constant is $n^r(n-1)!/8$ by $\int_{\overline{\mathcal{M}}_{1,1}}3\psi_1=1/8$ and the forgetful identity for $\Theta$. For $g\ge2$ consider the vertices $d\epsilon_i$ of the degree simplex. Each unused $\kappa$ contributes $2g-2+n$. At a cotangent vertex use positivity of the BGW numbers~\cite[Lemma~1]{GNYZ}. At a $\kappa$ vertex apply the forgetful identity to replace $\kappa_d$ by $\psi_{n+1}^d$ with one more marking and $\Theta_{g,n+1}$. At a Hodge vertex use~\cite[Section 4.4]{P} and the forgetful formula, namely
\begin{equation}\label{eq:endpoint}
 H_{g,n}=\int_{\overline{\mathcal{M}}_{g,n}}\Theta_{g,n}\lambda_{g-1},\quad
 H_{g,1}=\frac{1-4^{-g}}g|B_{2g}|,\quad H_{g,n+1}=(2g-2+n)H_{g,n}.
\end{equation}
These formulas also determine $H_{g,0}$ for $g\ge2$. Hence the support contains every vertex. It is $M$-convex by~\cite{BH}. If a support vector exceeds a prescribed target at $i$ and falls short at $j$, exchange with $d\epsilon_j$ at $i$. The only possible receiving coordinate is $j$. Iteration reaches the target.
\end{proof}

\subsection{Balancing super intersection numbers}\label{subsec:balance}
The following corollary extends the three balancing inequalities of Liu and Xu~\cite[Theorem~1.1]{LX} to intersections with $\Theta_{g,n}$. We follow Hashemi~\cite[Corollary~D]{H} in deducing balancing from symmetry and log-concavity. Theorem~\ref{thm:strict} also settles the equality cases for all three families.

\begin{corollary}\label{cor:balance}
Let $g\ge2$, $n\ge0$ and let $0\le p<q$ be integers with $p+q\le g-1$. Let $P$ be any monomial of codimension $g-1-p-q$ in the $\psi_i$, $\kappa_a$ and $\lambda_j$. For $n\ge2$ let $P_\psi$ be any such monomial omitting $\psi_1$ and $\psi_2$. Then
\begin{align*}
 \int_{\overline{\mathcal{M}}_{g,n}}\Theta_{g,n}\psi_1^p\psi_2^q P_\psi
 &\le \int_{\overline{\mathcal{M}}_{g,n}}\Theta_{g,n}\psi_1^{p+1}\psi_2^{q-1} P_\psi
 \qquad(n\ge2),\\
 \int_{\overline{\mathcal{M}}_{g,n}}\Theta_{g,n}\kappa_p\kappa_q P
 &\le \int_{\overline{\mathcal{M}}_{g,n}}\Theta_{g,n}\kappa_{p+1}\kappa_{q-1} P,\\
 \int_{\overline{\mathcal{M}}_{g,n}}\Theta_{g,n}\lambda_p\lambda_q P
 &\le \int_{\overline{\mathcal{M}}_{g,n}}\Theta_{g,n}\lambda_{p+1}\lambda_{q-1} P.
\end{align*}
Empty products, $\kappa_0$ and $\lambda_0$ are allowed. Equality holds in each case if and only if $q=p+1$.
\end{corollary}
\begin{proof}
Fix distinct coordinates $i,j$ in~\eqref{eq:F} and let $A_t$ be as in~\eqref{eq:slice}. For $0<t<b$ we have $g\ge3$. Set $\beta_i=t-1$, $\beta_j=b-t-1$ and keep the other indices fixed. Then $|\boldsymbol{\beta}|=g-3$. Differentiation cancels the factorials in~\eqref{eq:F}, so the $i,j$ principal submatrix of $H_{\boldsymbol{\beta}}$ is
\[
 \begin{pmatrix} A_{t+1}&A_t\\ A_t&A_{t-1}\end{pmatrix}.
\]
By Lorentzianity from~\eqref{eq:volume}, $H_{\boldsymbol{\beta}}$ has at most one positive eigenvalue. The displayed matrix has positive diagonal entries by Lemma~\ref{lem:positive}, so it has exactly one positive eigenvalue. Its determinant is nonpositive, giving $A_t^2\ge A_{t-1}A_{t+1}$ for the unnormalized integrals.

Take $b=p+q$ and use $(x_1,x_2)$, $(y_1,y_2)$ or $(z_1,z_2)$, respectively. The fixed powers $\widetilde\psi_u$ and $\zeta_v^d$ in~\eqref{eq:volume} are already in $W$, so the two indices are $p,q$ in every case. Relabeling the first two markings preserves $\Theta_{g,n}$ and $P_\psi$, while the two $\kappa$ or $\lambda$ factors commute. Thus $A_t=A_{b-t}$. For $q=p+1$ this gives equality. For $p+1<q$ the ratios $A_t/A_{t-1}$ are nonincreasing, so
\[
 \frac{A_{p+1}}{A_p}\ \ge\ \frac{A_q}{A_{q-1}}
 =\frac{A_p}{A_{p+1}}.
\]
Positivity gives $A_p\le A_{p+1}$, proving all three inequalities.

For $0<t<b$, the vector $\epsilon_i$ has positive square, so its $H_{\boldsymbol{\beta}}$-orthogonal complement is negative definite by Theorem~\ref{thm:strict}. The plane spanned by $\epsilon_i,\epsilon_j$ therefore has signature $(1,1)$, proving~\eqref{eq:slice}. The ratios are then strictly decreasing, so $A_p<A_{p+1}$ whenever $p+1<q$.
\end{proof}

For fixed total degree in each family, repeated balancing strictly increases the integral until the indices within each family differ by at most one. Thus the maximizer is unique up to permutations within the three families.

\subsection{Testing a null vector on a separating divisor}
Assume $g\ge3$ and $|\boldsymbol{\beta}|=g-3$. For $c\in\ker H_{\boldsymbol{\beta}}$ let $B=\sum_i c_iL_i$. On either cover consider
\[
 Q(A,D)=\int_Z AD\,W\prod_i L_i^{\beta_i}.
\]
By~\cite[Corollary 5.23]{LuZ}, $Q$ has at most one positive direction on the entire real $(1,1)$ space. Each $L_i$ has positive square by Lemma~\ref{lem:positive}. Since $Q(B,B)=Q(B,L_i)=0$, semidefiniteness on $L_i^\perp$ places $B$ in the radical of $Q$. Hodge type and Poincar\'e duality give
\begin{equation}\label{eq:rad}
 B W\prod_i L_i^{\beta_i}=0\quad\text{in }H^*(Z,\mathbb{R}).
\end{equation}
Put $b_v=\beta_{n+r+v}$, $b=\sum_v b_v$. Multiply by a boundary divisor $D$ from $\overline{\mathcal{M}}_{g,n+r}$, push down the projective bundles, and add the two components with weights $K/e$ using their respective degrees. Flat base change along $\pi$ identifies the sum of the two spin pushforwards with $\pi^*\Theta_{g,n}$. This yields
\begin{equation}\label{eq:boundary}
 0=\int_{\overline{\mathcal{M}}_{g,n+r}}D\,\pi^*\Theta_{g,n}\prod_u\widetilde\psi_u\,
 \sum_i c_i\prod_{a\le n+r}L_a^{\beta_a+\delta_{ia}}
              \prod_v\lambda_{b_v+\delta_{i,n+r+v}} .
\end{equation}
This use of the full class avoids extending Proposition~\ref{prop:parity} to arbitrary boundary insertions.

\begin{lemma}\label{lem:one}
If at most one of the last $\ell$ coordinates of $c$ is nonzero, then $c=0$.
\end{lemma}
\begin{proof}
Partition the first $n+r$ labels as $S\sqcup T$ and put $b_T=\sum_{a\in T}\beta_a$. Use the gluing divisor with $g_T=1+b_T$, $g_S=g-g_T$. Both vertices stay stable after forgetting the extra markings. The node is a new marking of exponent zero on each side. Take $D=\xi_*1$ for the clutching map $\xi$ with labeled branches. Stabilization after forgetting the extra points commutes with this clutching because both vertices remain stable. Thus $\pi^*\Theta_{g,n}$ restricts to the external product of the two pulled-back Norbury classes. A retained extra point on either vertex gives its cotangent class with just the original markings and the node retained there. Applying~\eqref{eq:kappa} separately on each side leaves $g_\bullet-1$ degrees available on that vertex. Since $\lambda_j$ restricts to $\sum_{i=0}^j\lambda_i\boxtimes\lambda_{j-i}$, the $T$ vertex has no room for an increment or any positive Hodge degree.

First take $S=\varnothing$. Then $g_S=2+b$, so the sole possible Hodge coefficient in~\eqref{eq:boundary} multiplies two positive integrals and must vanish. Next take $S=\{i\}$ for any $i\le n+r$. Here $g_S=2+\beta_i+b$. The only remaining term is $c_i$ times two positive factors. This proves the assertion, including the case of no Hodge variables.
\end{proof}

\section{Strictness with several Hodge variables}\label{sec:strict}
Assume $\ell\ge1$. Work on one fixed component and set
\[
 \Omega=c_R(V)\prod_u\widetilde\psi_u\prod_{a\le n+r} L_a^{\beta_a},
 \qquad A_v=d+b_v,\qquad t=\dim Y-\operatorname{codim}\Omega=b+2 .
\]
We use the same symbol $\Omega$ on $Y$ and on $Z$ for its pullback. For a product $P$ of nonnegative linear combinations of the $\zeta_v$ let
\[
 K(P)=\{x\in H^{1,1}(Z,\mathbb{R}):\Omega Px=0\}.
\]
By~\eqref{eq:rad}, $B\in K(\prod_v\zeta_v^{A_v})$. We show that its projective coordinates vanish at all $i$ with $2b_i\le b$. There is at most one remaining index. We will repeatedly use
\begin{equation}\label{eq:pos}
 \int_Z\Omega\prod_v\zeta_v^{d+t_v}>0\qquad
 (t_v\in\mathbb{Z}_{\ge0},\ \textstyle\sum_v t_v=b+2),
\end{equation}
which follows from~\eqref{eq:volume} and Lemma~\ref{lem:positive}.

\subsection{Decomposing the kernel}
Following Hu~\cite[Theorem~4.18]{Hu}, we decompose the kernel. We derive the inclusion for our fixed class $\Omega$, which contains the top Chern class of the spin bundle.

Give $U=\Omega H^*(Z,\mathbb{R})$ the grading by preimages, so that $U^{p,q}=\Omega H^{p,q}(Z)$ after complexification. Since $\Omega$ is a product of top Chern classes of nef bundles, the descent theorem of Li and Zheng~\cite[Theorem~5.10]{LiZ} makes $U$ a Hodge--Lefschetz module of weight $\dim Z-\operatorname{codim}\Omega$, polarized by the K\"ahler cone. Multiplications by any list of the $\zeta_v$, with repetitions allowed, form a quasi-polarizing tuple. Indeed they commute, and adding a fixed K\"ahler class to any nonnegative linear combination of them gives a K\"ahler class.

Let $D$ act by multiplication by a real $(1,1)$ class and write $M_j(U,D)$ for its monodromy filtration centered at zero. If $a\ge1$ and $\Omega D^{a+2}\ne0$, then
\begin{equation}\label{eq:mono}
 M_{a-1}(U,D)\cap U^{1,1}=\ker(D^a|_{U^{1,1}}).
\end{equation}
Indeed, take homogeneous Jordan chains by choosing homogeneous representatives of bases of $\ker D^{s+1}/(\ker D^s+D\ker D^{s+2})$ for all $s\ge0$. A chain $w,Dw,\ldots,D^s w$ has weights $s,s-2,\ldots,-s$. The unique chain starting in bidegree $(0,0)$ starts at $\Omega$ and has $s\ge a+2$. Its second vector has weight $s-2\ge a$ and survives $D^a$. Every other chain meeting $(1,1)$ starts there, and its initial vector is killed by $D^a$ precisely when its weight is at most $a-1$. This also shows that the filtration respects the bigrading.

Write $A=(A_1,\ldots,A_\ell)$. For an integer vector $0\le h\le A$, put $a=\sum_v h_v$ and
\[
 S=\{v:h_v>0\},\qquad P_h=\prod_v\zeta_v^{h_v},\qquad D_h=\sum_v h_v\zeta_v.
\]
Assume $a>0$. For every $D=\sum_{v\in S}s_v\zeta_v$ with $s_v>0$ we have
\[
 \int_Z\Omega D^{a+2}P_{A-h}>0 .
\]
Indeed, for any $j\in S$ the term $P_h\zeta_j^2$ in $D^{a+2}$ contributes a positive multiple of $\int_Z\Omega P_A\zeta_j^2$ by~\eqref{eq:pos}. All other terms are nonnegative by nefness. In particular~\eqref{eq:mono} applies to every such $D$.

The degree $a-1$ case of the Cattani--Kaplan--Schmid purity theorem~\cite[Theorem~2.19 and Remark~2.20]{LiZ}, applied to the list with $h_v$ copies of $\zeta_v$, gives on $U$
\[
 \ker P_h\subseteq M_{a-1}(U,D_h)+
     \sum_{v\in S}\ker P_{h-\epsilon_v}.
\]
Take real $(1,1)$ parts, apply~\eqref{eq:mono} and pull back by $x\mapsto\Omega x$. The kernel of this map lies in every summand. Thus
\[
 K(P_h)\subseteq K(D_h^a)+\sum_{v\in S}K(P_{h-\epsilon_v}).
\]
For $a=1$ we have $P_h=D_h$. Induction on $a$ now gives
\begin{equation}\label{eq:split}
 K(P_A)\subseteq
 \sum_{\substack{0\le h\le A\\h\ne0}}K\bigl(D_h^{\sum_v h_v}\bigr).
\end{equation}

\subsection{The projective coordinates}
Fix a summand in~\eqref{eq:split}, with $h,a,S$ as above, and take $x\in K(D_h^a)$. By constancy of the monodromy filtration~\cite[Proposition~2.14]{LiZ} and~\eqref{eq:mono}, we have $\Omega D^a x=0$ for every positive choice of the $s_v$ on $S$. Equating coefficients gives
\begin{equation}\label{eq:monomials}
 \Omega x\prod_{v\in S}\zeta_v^{q_v}=0
 \qquad(q_v\ge0,\ \textstyle\sum_{v\in S}q_v=a).
\end{equation}

Write $x=y+\sum_v u_v\zeta_v$ uniquely by the projective bundle formula, with $y$ pulled back from $Y$. Fix $i$. If $S$ contains $j\ne i$, put $t_j=b$ and all other $t_v=0$. Since $\sum_{v\in S}(d+t_v)=|S|d+b\ge\sum_{v\in S}A_v\ge a$, we can choose $q_v\le d+t_v$ on $S$ summing to $a$. Multiplying~\eqref{eq:monomials} by the remaining powers gives $\Omega x\prod_v\zeta_v^{d+t_v}=0$. Test against $\zeta_i-\lambda_1$. For every summand except $u_i\zeta_i$, pushing down the $i$th factor gives $\lambda_1-\lambda_1=0$ by~\eqref{eq:push}. The remaining term gives
\[
 0=u_i\int_Y\Omega(\lambda_2-\lambda_1^2)\prod_{v\ne i}\lambda_{t_v}.
\]
Mumford's relation $\lambda_1^2=2\lambda_2$ and~\eqref{eq:pos} force $u_i=0$. It remains to consider $S=\{i\}$, where all other projective coordinates already vanish. If $u_i\ne0$, put $D=-y/u_i$ and $p=b_i$. Completing the exponent to $d+p$ and then to $d+p+1$, and taking exponent $d$ in all other factors, gives on $Y$
\begin{equation}\label{eq:pair}
 \Omega(\lambda_{k+1}-D\lambda_k)=0 \qquad (k=p,p+1).
\end{equation}

\subsection{Restriction to a genus-two tail}
\begin{proposition}\label{prop:tail}
Fix any nonnegative exponents $\beta_a$ for $a\le n+r$ and define $\Omega$ as above. Let $t=g-1-\sum_{a\le n+r}\beta_a$. For any integer $p\ge0$ with $t\ge2p+2$, no real $(1,1)$ class $D$ on $Y$ satisfies both equations in~\eqref{eq:pair}.
\end{proposition}
\begin{proof}
We induct on $p$ simultaneously for all such data, allowing additional original markings of exponent zero. On each such cover
\begin{equation}\label{eq:nonzero}
 \Omega\lambda_j\ne0\qquad(0\le j\le t)
\end{equation}
by pairing with $\lambda_{t-j}$ and using Lemma~\ref{lem:positive} with two Hodge factors. For $p=0$ the two equations give $\Omega\lambda_2=\Omega\lambda_1^2=2\Omega\lambda_2$, a contradiction.

For $p\ge1$ we have $g\ge5$. Split off a genus-two tail without any of the given markings. The central component has genus $g-2$ and carries every original and extra marking. Choose NS gluing with an even tail and central parity $\sigma$. Let $Y_T,Y_C$ be covers as in Section~\ref{sec:volume}, each with its attaching point included as an original marking. We explain the pullback of an arbitrary $D$, which need not descend from the moduli space.

Use the proper spin clutching correspondence of~\cite[Section~2]{N}. On a proper generically finite stack cover of $Y_T\times Y_C$ we may identify the two marking gerbes with opposite bands and glue the roots. The log residues identify the squares up to the sign required at the node, so the remaining choice of a square root is finite. This gives a map to $X^\sigma$. Form the fiber product with $Y$. The fiber product is proper over $Y_T\times Y_C$ with nonempty generic fiber, since $Y$ surjects onto $X^\sigma$. Take the closure of a closed point of the generic fiber and then a smooth projective cover as in Section~\ref{sec:volume}. We obtain
\[
 Y\xleftarrow{\rho} W'\xrightarrow{\nu}Y_T\times Y_C,\qquad \deg\nu>0,
\]
with $\nu$ generically finite even if $Y$ has positive-dimensional fibers over this boundary. Put $\Omega_T=c_3(V_T)$ and use the same marking exponents for $\Omega_C$. Normalization at the NS node and the splitting of the Hodge bundle give
\[
 \rho^*\Omega=\nu^*(\Omega_T\boxtimes\Omega_C),\qquad
 \rho^*\lambda_k=\nu^*\sum_{a=0}^k\lambda_a^T\boxtimes\lambda_{k-a}^C .
\]
Apply $(\deg\nu)^{-1}\nu_*\rho^*$ to~\eqref{eq:pair}. The image of $D$ decomposes as $D_T\boxtimes1+1\boxtimes D_C+D_{\rm mix}$ with mixed term in $H^1(Y_T)\otimes H^1(Y_C)$. Since $\dim Y_T=4$, extract the tail components of real degrees six and eight. The mixed term contributes to neither, since its tail degree is odd. Set
\[
 a=\frac{\int_{Y_T}\Omega_TD_T}{\int_{Y_T}\Omega_T\lambda_1^T}.
\]
The denominator is positive by~\eqref{eq:volume} and Lemma~\ref{lem:positive} in genus two with one Hodge factor. Dividing out the nonzero factor $\Omega_T$ in degree six and integrating in degree eight gives, with Hodge classes now on $Y_C$,
\begin{align}
 \Omega_C(\lambda_{k+1}-D_C\lambda_k)&=0,\label{eq:tail1}\\
 \Omega_C((1-a)\lambda_k-D_C\lambda_{k-1})&=0\qquad(k=p,p+1).\label{eq:tail2}
\end{align}
Compare~\eqref{eq:tail1} at $p$ and~\eqref{eq:tail2} at $p+1$. The residual degree on the center is $t-2\ge2p\ge p+1$, so~\eqref{eq:nonzero} implies $a=0$. Taking $k=p$ in both equations now gives~\eqref{eq:pair} on $Y_C$ for $(p-1,t-2)$, with the attaching point of exponent zero. The required bound is $t-2\ge 2(p-1)+2$. Induction completes the proof.
\end{proof}

\begin{proof}[Proof of Theorem~\ref{thm:strict}]
If $2b_i\le b$, then $t=b+2\ge2b_i+2$. Proposition~\ref{prop:tail} rules out~\eqref{eq:pair} with $p=b_i$. Thus the $i$th projective coordinate vanishes on every summand of~\eqref{eq:split}, and hence on their sum. Thus $B$ has at most one nonzero projective coordinate. Lemma~\ref{lem:one} gives $c=0$. The same lemma suffices when $\ell=0$. Positivity and the upper bound of one positive direction now give the asserted inertia.
\end{proof}

\section{An exact recurrence for the one-point polynomial}\label{sec:ilw}
For the asymptotic analysis we need only the nonnegativity following~\eqref{eq:volume} and the endpoint~\eqref{eq:endpoint} from the geometric argument. We first transfer the Hodge deformation of the KdV two-point functions. We then use the Lax description of the intermediate long wave (ILW) hierarchy to extract all coefficients of $P_g$.

\subsection{Transfer of the two-point identities}
Put $\Lambda(\mu)=\sum_j\mu^j\lambda_j$. Consider the two connected potentials
\begin{equation}\label{eq:potential}
 F^\star=\sum_{2g-2+n>0}\frac{\varepsilon^{2g}}{n!}
 \int_{\overline{\mathcal{M}}_{g,n}} C^\star_{g,n}\Lambda(\mu)
       \prod_{i=1}^{n}\left(\sum_{a\ge0}t_a\psi_i^a\right),
 \qquad C^W_{g,n}=1,\quad C^T_{g,n}=\Theta_{g,n}.
\end{equation}
Here $x=t_0$, $\partial_a=\partial/\partial t_a$, and subscripts on $F$ denote time derivatives. We often suppress the superscript. Write $v=F_{00}$ and $v_r=\partial_x^r v$ for $r\ge0$. The Bernoulli numbers are defined by $z/(e^z-1)=\sum_{j\ge0}B_j z^j/j!$.

\begin{proposition}\label{prop:transfer}
There are differential polynomials $\Omega_{ij}$, formal in $\varepsilon^2$ and independent of $\star$, such that
\[
 F^\star_{ij}=\Omega_{ij}(v^\star,\partial_x v^\star,\ldots).
\]
The coefficient of $\varepsilon^{2g}$ uses finitely many jets and is a polynomial in $\mu$ of degree at most $g$.
\end{proposition}
\begin{proof}
At $\mu=0$ and unit dispersion this is the canonical KdV two-point identity~\cite[Sections 1.2, 2.3 and 4]{DYZ}, applied to the Kontsevich--Witten and Br\'ezin--Gross--Witten tau functions by~\cite{Kon} and~\cite[Theorem 5.20]{CGG}. In~\cite[(5.13)]{CGG} with $r=2$, the time of index $2a+1$ is our $t_a/(2a+1)!!$.

To restore dispersion, give the $r$th jet weight $r+2$. The canonical two-point polynomial of indices $i,j$ has weight $2(i+j+1)$. Indeed the KdV derivation $D_i$ raises weight by $2i+1$ by~\cite[(62)--(65)]{DYZ}. The second spatial derivative of the polynomial is $D_iD_jv$ by tau symmetry, and the constant term vanishes. By dimension, at $\mu=0$ we recover $F$ from the unit-dispersion potential by multiplying by $\varepsilon^2$ and replacing $t_a$ by $\varepsilon^{2(a-1)/3}t_a$ for $W$, or by $\varepsilon^{2a}t_a$ for $T$. Thus the scaled jet $\varepsilon^r v_r$ acquires a factor $\varepsilon^{(r+2)/3}$ or $\varepsilon^{r+2}$, respectively. Homogeneity gives the same two-point polynomial in the scaled jets for both theories. Each monomial has even total derivative order.

Let $\eta=1$ for $W$ and $\eta=0$ for $T$. Mumford's formula~\cite{Mum} gives, modulo terms annihilated by two time derivatives,
\begin{align}
 \partial_\mu F&=\sum_{l\ge1,\ l\ {\rm odd}}
   \frac{B_{l+1}\mu^{l-1}}{l+1}\,\mathcal{A}_l(F),\label{eq:grr}\\
 \mathcal{A}_l(F)&=\partial_{l+\eta}F-\sum_{a\ge0}t_a F_{a+l}
    +\tfrac12\sum_{a+b=l-1}(-1)^a(\varepsilon^2 F_{ab}+F_aF_b).\notag
\end{align}
Indeed $c(\mathbb{E})c(\mathbb{E}^\vee)=1$ gives
$\partial_\mu\log\Lambda(\mu)=\sum_{l\ {\rm odd}}l!\mu^{l-1}\operatorname{ch}_l(\mathbb{E})$.
In the $\kappa_l$ term, forgetting a new point gives $\psi_{n+1}^{l+1}$ in the ordinary theory. For $T$ the relation $\Theta_{g,n+1}=\psi_{n+1}\pi^*\Theta_{g,n}$ uses one of these powers. Corrections at old markings vanish on multiplication by $\psi_{n+1}^{l+1}$. The gluing formulas for $\Theta$ and $\Lambda$ give the two boundary terms. At a nonseparating node the extra trivial Hodge quotient leaves $\Lambda$ unchanged, and the increase in genus supplies $\varepsilon^2$. In genus zero with two external markings the potentially unstable translation term vanishes by degree.

Introduce the derivation
\[
 X_l=\partial_{l+\eta}-\sum_{a\ge0}t_a\partial_{a+l}
             +\sum_{a+b=l-1}(-1)^a F_a\partial_b .
\]
Differentiating twice gives
\begin{align*}
 R_{l,ij}&:=\partial_i\partial_j\mathcal{A}_l(F)-X_l F_{ij}\\
 &=-F_{i+l,j}-F_{i,j+l}
    +\sum_{a+b=l-1}(-1)^a
       \left(F_{ai}F_{bj}+\tfrac{\varepsilon^2}{2}F_{abij}\right).
\end{align*}
Neither this expression nor the commutator
\[
 [\partial_x,X_l]=-\partial_l+\sum_{a+b=l-1}(-1)^a F_{a0}\partial_b
\]
contains the translation index.

We construct the differential polynomials before substituting either solution. In the polynomial ring on symbols $v_0,v_1,\ldots$, let $\delta v_r=v_{r+1}$ and use formal series in $\varepsilon^2,\mu$. For a candidate family $\Omega$ introduce derivations
\[
 D_k v_r=\delta^{r+1}\Omega_{0k}.
\]
This is the chain rule for $\partial_k$ when the two-point identities hold, since $\partial_k v_r=\partial_x^{r+1}F_{0k}$. Write $\mathcal{R}_{l,ij}$ for the expression for $R_{l,ij}$ above with $F_{ab}$ replaced by $\Omega_{ab}$ and $F_{abij}$ by $D_iD_j\Omega_{ab}$. The corresponding expression for $[\partial_x^r,X_l]v$ is
\[
 \mathcal{C}_{l,r}=
 \sum_{s=0}^{r-1}\delta^s\left[
 \left(-D_l+\sum_{a+b=l-1}(-1)^a\Omega_{a0}D_b\right)v_{r-1-s}
 \right],
\]
with the empty sum equal to zero. Starting at the KdV polynomials, solve at fixed jet variables
\[
 \partial_\mu\Omega_{ij}=
 \sum_{\substack{l\ge1\\ l\ {\rm odd}}}
 \frac{B_{l+1}\mu^{l-1}}{l+1}
 \left(\mathcal{R}_{l,ij}-
 \sum_{r\ge0}\frac{\partial\Omega_{ij}}{\partial v_r}
       \bigl(\delta^r\mathcal{R}_{l,00}+\mathcal{C}_{l,r}\bigr)\right).
\]
The coefficient of $\mu^{q-1}$ on the right determines $[\mu^q]\Omega_{ij}$ after division by $q$. Only finitely many indices $l$ enter at each step, and each coefficient in the two formal parameters involves finitely many jets.

To check this construction, write $Q_{ij}$ for $\Omega_{ij}$ evaluated at the jets of either solution. Assume $F_{ij}=Q_{ij}$ modulo $\mu^q$ for all $i,j$, starting with $q=1$. Time derivatives preserve this congruence. In particular the formal expressions $\mathcal{R}_{l,ij}$ and $\mathcal{C}_{l,r}$ evaluate to $R_{l,ij}$ and $[\partial_x^r,X_l]v$ modulo $\mu^q$. By~\eqref{eq:grr},
\[
 \partial_\mu v_r=\sum_{\substack{l\ge1\\ l\ {\rm odd}}}
 \frac{B_{l+1}\mu^{l-1}}{l+1}
 \left(X_lv_r+[\partial_x^r,X_l]v+\partial_x^rR_{l,00}\right).
\]
The last two terms cancel their counterparts in the equation for $\Omega_{ij}$ when we differentiate $Q_{ij}$. Subtracting gives
\[
 \partial_\mu(F_{ij}-Q_{ij})\equiv
 \sum_{\substack{l\ge1\\ l\ {\rm odd}}}
 \frac{B_{l+1}\mu^{l-1}}{l+1}X_l(F_{ij}-Q_{ij})
 \equiv0\pmod{\mu^q}.
\]
This proves the identities modulo $\mu^{q+1}$ and completes the induction.

Finally we justify specialization in $\mu$. Let $w=[\varepsilon^0]F^W_{00}$. It is independent of $\mu$, and the genus-zero formula for ordinary descendants gives $w=\sum_{a\ge0}t_a w^a/a!$ by Lagrange inversion. At $t_1=t_2=\cdots=0$ one has $w=x$ and $\partial_a w=x^a/a!$ for $a\ge1$. The Jacobian of any initial segment of $(w,\partial_x w-1,\partial_x^2 w,\ldots)$ with respect to $(x,t_1,t_2,\ldots)$ at the origin is the identity. Thus evaluation on the jets of $w$ is injective on polynomials, by the formal inverse function theorem.

By the rank of $\mathbb{E}$, every coefficient of $\varepsilon^{2g}$ in $F^W$ and its time derivatives has $\mu$-degree at most $g$. Suppose the same bound holds for $\Omega_{ij}$ through order $\varepsilon^{2g-2}$. Under substitution of the ordinary jets, these lower orders contribute to order $\varepsilon^{2g}$ with $\mu$-degree at most $g$, by addition of degrees in products. Hence for $q>g$ the coefficient $[\varepsilon^{2g}\mu^q]\Omega_{ij}$ vanishes on the jets of $w$. Injectivity proves the bound, starting with $g=0$.
\end{proof}

\begin{corollary}\label{cor:ilw}
With $S(z)=\sin(z/2)/(z/2)$, the field $U=S(\sqrt\mu\,\varepsilon\partial_x)F^T_{00}$ satisfies the ILW hierarchy in the normalization of~\cite{B,BR}.
\end{corollary}
\begin{proof}
Fix $\mu\in\mathbb{C}$. For $W$ the assertion is~\cite[Theorem~1.1]{B}, with its parameters $\hbar,\varepsilon$ replaced by $\varepsilon^2,\mu$. For either theory the left side of the $k$th flow is
$S(\sqrt\mu\,\varepsilon\partial_x)\partial_x\Omega_{0k}$.
The right side is a differential polynomial in the same jets after substituting $U=S(\sqrt\mu\,\varepsilon\partial_x)v$. Polynomiality at fixed dispersion order follows also from~\cite[Section 5.1 and (4.1)]{B}. If the difference had a first nonzero coefficient in $\varepsilon$, that polynomial would vanish on the ordinary jets of $w$, contradicting the injectivity just proved. This gives the flow for $T$. We henceforth take $\mu=1$.
\end{proof}

\subsection{The small phase space and the Lax operator}
Set $t_j=0$ for $j\ge1$ after taking time derivatives and write $y=(1-x)^{-1}$. Adding an exponent-zero marking multiplies a correlator with $n$ markings by $2g-2+n$. Starting with $c_{g,k}$, the coefficient of $x^h/h!$ in $[\varepsilon^{2g}]F^T_{0k}$ is therefore $c_{g,k}\prod_{s=0}^h(2g-1+s)$. Summation gives
\begin{equation}\label{eq:small}
 F_{0k}^T=\sum_{g\ge k+1}(2g-1)c_{g,k}(\varepsilon y)^{2g}.
\end{equation}
Apply the formal Borel transform $\mathcal{B}((\varepsilon y)^m)=z^{m-1}/(m-1)!$ for $m\ge1$. It sends $\varepsilon\partial_x$ to multiplication by $z$ and products to convolution $(A*B)(z)=\int_0^z A(t)B(z-t)\,\mathrm{d} t$. By~\eqref{eq:endpoint} and the tangent series,
\begin{equation}\label{eq:initial}
 \mathcal{B} F^T_{00}=\sum_{g\ge1}\frac{c_{g,0}z^{2g-1}}{(2g-2)!}
   =\frac z8\sec^2(z/4),\qquad \widehat U(z)=\mathcal{B} U=\tfrac12\tan(z/4).
\end{equation}

Let $T=e^{\mathrm{i}\varepsilon\partial_x}$. Specialize~\cite[Theorem 1]{BR} at $\tau=-1$, and let $L$ be the formal difference operator with $L+\log L=T+U+\mathrm{i}\varepsilon\partial_x$. Write $r_{m,j}=[T^j]L^m$. In this and subsequent sections $m$ is the power of $L$. Define
\[
 p_{m-1}(v)=\prod_{j=1}^{m-1}(v-1/j)=\sum_{k=0}^{m-1} p_{m-1,k}v^k,
 \qquad f(z)=1/S(z).
\]
\begin{proposition}\label{prop:lax}
The following recurrence determines $P_g$ from $m=1,\ldots,g$. Put
\begin{align}
 b_{m,m-1}(z)&=f(z)\frac{2\sin(mz/2)}{z}\widehat U(z),\label{eq:start}\\
 b_{m,j-1}(z)&=f(z)\left[-b_{m,j}(z)
  +\frac{2}{z}\big((\sin(jz/2)\widehat U)*b_{m,j}\big)(z)\right],
   \quad 1\le j<m .\label{eq:recur}
\end{align}
Then
\begin{equation}\label{eq:tri}
 \frac{f(z)b_{m,0}(z)}{m!}
  =\sum_{g\ge1}\frac{z^{2g-1}}{(2g-2)!}\sum_{k=0}^{m-1}p_{m-1,k}c_{g,k},
\end{equation}
with $c_{g,k}=0$ for $k\ge g$.
\end{proposition}
\begin{proof}
Take $d=m-1$ and $\tau=-1$ in~\cite[(3.4)--(3.5)]{BR}. The polynomial $P_m$ of that reference becomes $v p_{m-1}(v)$, and the residue expression for the Lax flow gives
$\partial_x(r_{m,0}/m!)=\sum_k p_{m-1,k}\partial_k U$.
Restricting to the small phase space and integrating in $x$ gives
\[
 r_{m,0}/m!=\sum_k p_{m-1,k}S(\varepsilon\partial_x)F^T_{0k}.
\]
Indeed $r_{m,j}$ for $j<m$ is a formal series in $\varepsilon y$ with zero constant term. The coefficients of $L$ have differential degree zero with $\deg\varepsilon=-1$ by~\cite[Section 3.2]{BR}, so only the scaled derivatives $(\varepsilon\partial_x)^r U$ occur, and $L=T$ at $U=0$. The right side also has no constant term in $y$ by~\eqref{eq:small}, and $\partial_x=y^2\partial_y$.

Taking the coefficient of $T^j$ in the commutator of $T+U+\mathrm{i}\varepsilon\partial_x$ with $L^m$ gives
\[
 (T-1)r_{m,j-1}=\big((T^j-1)U\big)r_{m,j}-\mathrm{i}\varepsilon\partial_x r_{m,j}.
\]
Use $r_{m,m}=1$ separately, then set $b_{m,j}=e^{-\mathrm{i} jz/2}\mathcal{B} r_{m,j}$ for $j<m$. In the convolution the phase at arguments $t,z-t$ is $e^{\mathrm{i} jt/2}e^{\mathrm{i} j(z-t)/2}=e^{\mathrm{i} jz/2}$. Canceling this common factor and using $e^{\mathrm{i} z}-1=2\mathrm{i} e^{\mathrm{i} z/2}\sin(z/2)$ gives~\eqref{eq:start} and~\eqref{eq:recur}. Applying $\mathcal{B}$ to the integrated identity gives~\eqref{eq:tri}. The triangular system has unit diagonal because $p_{m-1}$ is monic.
\end{proof}

\section{Separating the dominant singularity}\label{sec:sing}
\subsection{Newton expansion}
Put $z=2\pi w$ and define
\[
 H(w,u)=\sum_{g\ge1}\frac{(2\pi w)^{2g-1}}{(2g-2)!}P_g(u),
 \qquad D_m(u)=\prod_{j=1}^m(j-u).
\]
Expanding $(1-uv)^{-1}$ at the Newton nodes $1,1/2,\ldots$ gives
\[
 \frac1{1-uv}=\sum_{m\ge1}\frac{m!\,u^{m-1}}{D_m(u)}p_{m-1}(v).
\]
Indeed the remainder after $m$ terms is $u^mp_m(v)/((1-uv)\prod_{j=1}^m(1-u/j))$. The remainder is divisible by $u^m$ as a formal power series in $u$
with polynomial coefficients in $v$.  For each $g$ apply the linear
functional $v^k\mapsto c_{g,k}$ coefficientwise in $u$.
Since $c_{g,k}=0$ for $k\ge g$, the left side becomes $P_g(u)$.
Equation~\eqref{eq:tri} now gives the following identity, initially
as a formal power series in $w$ and $u$.
\begin{equation}\label{eq:sum}
 H(w,u)=f(z)\sum_{m\ge1}\frac{u^{m-1}}{D_m(u)}b_{m,0}(z).
\end{equation}

Separate the terms linear in $\widehat U$ from the rest. Write $H=H_L+H_R$ and $b_{m,0}=b^L_{m,0}+b^R_{m,0}$. Define
\[
 \alpha=-\tfrac z2\cot(z/2)+\mathrm{i} z/2,\qquad
 \beta=-\tfrac z2\cot(z/2)-\mathrm{i} z/2,\qquad
 \Phi_u(X)=\sum_{m\ge1}X^m/D_m(u).
\]
The linear term is
\begin{equation}\label{eq:linear}
 b^L_{m,0}=(-1)^{m-1}f(z)^m\frac{2\sin(mz/2)}{z}\widehat U(z)
 =\widehat U(z)\frac{\alpha^m-\beta^m}{\alpha-\beta}.
\end{equation}
Consequently
\begin{equation}\label{eq:HL}
 H_L=f(z)\widehat U(z)\frac{\Phi_u(u\alpha)-\Phi_u(u\beta)}{u(\alpha-\beta)} .
\end{equation}

\subsection{An integral over an ordered simplex}
In~\eqref{eq:recur} suppose that $n$ copies of $\widehat U$ occur, including the initial one. Let $l_i\ge1$ count the introduction of the $i$th copy and the subsequent steps without convolution before the next introduction. Thus $\sum l_i=m$. On $x_i>0$, $\sum x_i=1$, set $S_i=x_1+\dots+x_i$ and $j_i=l_i+\dots+l_n$. The contribution of this composition is
\begin{equation}\label{eq:simplex}
 \frac{(-1)^{m-n}}{z}
 \int_{\sum x_i=1}
 \prod_{i=1}^n
 \left[f(zS_i)^{l_i}\frac{2\sin(j_i z x_i/2)}{S_i}\widehat U(zx_i)\right]
 \mathrm{d} x_1\cdots\mathrm{d} x_{n-1}.
\end{equation}
For the induction, allow the recurrence to stop at $b_{m,q}$,
$0\le q<m$. In~\eqref{eq:simplex} take $\sum l_i=m-q$,
$j_i=q+l_i+\cdots+l_n$ and sign $(-1)^{m-q-n}$.
For $n=1$ this follows from~\eqref{eq:start} and $m-q-1$ multiplications
by $-f$. For the induction step apply the formula for $b_{m,q+l_n}$
and write the length of the last convolution
variable as $zx_n$. The preceding $n-1$ variables have total length
$z(1-x_n)$, so their normalized coordinates are $x_i/(1-x_n)$.
The change of variables in the inner simplex contributes
$(1-x_n)^{-(n-2)}$, the $n-1$ partial-sum denominators contribute
$(1-x_n)^{n-1}$, and the prefactor is $1/(z(1-x_n))$.
The new convolution differential cancels the new denominator $z$.
This leaves $1/z$ and gives~\eqref{eq:simplex} after the final
$l_n-1$ multiplications by $-f$.

We now justify~\eqref{eq:sum} analytically.  On $|w|\le\rho<1$ the
product of the sine factors in~\eqref{eq:simplex} is bounded by
$2^n e^{m|z|/2}$ since $\sum_i j_i x_i\le m$. The estimates
$\widehat U(zx_i)=O_\rho(|z|x_i)$ and $x_i\le S_i$ cancel all small
denominators, including the prefactor $1/z$. Summing the $2^{m-1}$
compositions gives $|b_{m,0}|\le C_\rho^m$. On any compact set of
$u$ avoiding the positive integers, the bound
$|D_m(u)|^{-1}\le C(m+1)^A/m!$ follows by taking logarithms of the
factors $|1-u/j|$ for $j>2\max|u|$. The same bound holds for
$(1-u)/D_m(u)$ near $u=1$. Thus the right side converges normally
off the possible poles and has at most a simple pole at $u=1$.
By the formal identity, its Taylor coefficients in $w$ agree near
$u=0$ with the corresponding polynomials in $H$, hence everywhere
off the poles by analytic continuation. In particular every Taylor
coefficient of the residue at $u=1$ vanishes. The residue of $H_L$
also vanishes, since $\alpha/\beta=e^{-\mathrm{i} z}$ and
$\alpha-\beta=\mathrm{i} z$ imply $\alpha e^\alpha=\beta e^\beta$.
Thus both $H_L$ and $H_R$ extend holomorphically across $u=1$.
Both are odd in $w$.

\subsection{Uniform control of the nonlinear terms}
Let $w=\rho e^{\mathrm{i}\theta}$, $\rho=1-\delta$, with $\delta$ positive and small. By oddness it suffices to consider $|\theta|\le\pi/2$. Put $F_*=f(2\pi\rho)$, $B(S)=f(2\pi\rho S)/F_*$ for $0<S\le1$, and $\nu=3/4$. Constants in the estimates below are independent of $m$ and $N$.

\begin{lemma}\label{lem:angle}
There exist $L_0,c_0>0$ such that
\begin{equation}\label{eq:angle}
 |f(zS)|\le F_* B(S)^\nu D(\theta),\qquad
 D(\theta)=
 \begin{cases}
 \exp(-c_0\theta^2/\delta^2),&|\theta|\le L_0\delta,\\
 e^{-\pi-1},& L_0\delta<|\theta|\le\pi/2 .
 \end{cases}
\end{equation}
\end{lemma}
\begin{proof}
Euler's sine product bounds $B(S)$ by $(1-\rho^2)/(1-\rho^2 S^2)$. In particular
\begin{equation}\label{eq:radbound}
 B(S)\le\frac{C\delta}{\delta+1-S},\qquad
 1-B(S)\ge\frac{c(1-S)}{\delta+1-S}.
\end{equation}
Retaining the first factor in the angular ratio gives
\[
 \frac{|f(zS)|}{f(2\pi\rho S)}
 \le\left(1+\frac{4\rho^2S^2\sin^2\theta}{(1-\rho^2 S^2)^2}\right)^{-1/2}.
\]
Choose $A$ large enough that $B(S)^{1-\nu}\le e^{-\pi-1}$ if $1-S>A\delta$. Otherwise the last bound is at most $(1+c_A\theta^2/\delta^2)^{-1/2}$. Choose $L_0$ large and then $c_0$ sufficiently small.
\end{proof}

\begin{proposition}\label{prop:rem}
Suppose $r=|u|$ is in a fixed sufficiently small neighborhood of $1$, $u\ne1$, and $\delta=\sqrt{r/N}$. With $E_N(r)=N^{1/4+r/2}e^{2\sqrt{Nr}}$ one has
\begin{equation}\label{eq:rem}
 |[w^N]H_R(w,u)|\le C E_N(r)
           \frac{\delta^{1+\nu}\log(2/\delta)}{|1-u|}.
\end{equation}
\end{proposition}
\begin{proof}
In~\eqref{eq:simplex} the product of the $2\sin$ factors is bounded by $2^n e^{\pi m|\sin\theta|}$. Moreover $|\widehat U(zx)|\le Cx/(\delta+1-x)$. Pull out $(F_*D(\theta))^m$ using Lemma~\ref{lem:angle}. For each $i<n$ sum over all positive $l_i$, since the last length is determined. By~\eqref{eq:radbound},
\[
 \sum_{a\ge1}B(S_i)^{\nu a}=\frac{B(S_i)^\nu}{1-B(S_i)^\nu}
 \le\frac{C\delta^\nu}{1-S_i}.
\]
With $S_0=0$, the inequalities $x_i\le S_i(1-S_{i-1})$ cancel all the denominators $S_i$ and $1-S_i$ in the resulting product. The cancellation follows from
$S_i(1-S_{i-1})-x_i=S_{i-1}(1-S_i)\ge0$. For $n\ge2$ we have
\[
 \int_{\sum x_i=1}\prod_i\frac{1}{\delta+1-x_i}\,
       \mathrm{d} x_1\cdots\mathrm{d} x_{n-1}\le C^n\log(2/\delta).
\]
On the region where every $x_i\le1/2$ the integrand is at most $2^n$.
On any of the $n$ remaining regions only one coordinate $x_i$ exceeds
$1/2$. The other factors are at most $2$, and the simplex at $x_i=t$
has coordinate volume $(1-t)^{n-2}/(n-2)!\le1$. Integrating
$(\delta+1-t)^{-1}$ over $1/2<t<1$ gives the logarithm. The remaining sum in $n$ is geometric with ratio $C\delta^\nu$. Hence
\begin{equation}\label{eq:brem}
 |b^R_{m,0}|\le C\delta^\nu\log(2/\delta)
             \left(F_*D(\theta)e^{\pi|\sin\theta|}\right)^m.
\end{equation}
Now $|D_m(u)|^{-1}\le C(m+1)^r/(m!|1-u|)$ by estimating the product from $j=2$. For $X\ge0$, $\sum_{m\ge0}(m+1)^rX^m/m!\le C(1+X)^re^X$ by the second moment of a Poisson variable. Take $X=rF_*D(\theta)e^{\pi|\sin\theta|}$. Since $F_*=\delta^{-1}+O(1)$, on $|\theta|\le L_0\delta$ we have
\[
 X\le r/\delta+C-c\theta^2/\delta^3 .
\]
Indeed $e^{-c_0v^2}\le1-c'v^2$ on $|v|\le L_0$, and $e^{\pi|\sin\theta|}=1+O(\delta)$ there. On the remaining arc $X\le rF_*/e$. In Cauchy's formula for~\eqref{eq:sum} the Gaussian integral contributes $O(\delta^{3/2})$, the outer factor $f$ costs $O(\delta^{-1})$ and $\rho^{-N}=\exp(N\delta+O(1))$. Together these give the power $\delta^{-1+\nu-r+3/2}$ before the logarithm and the pole factor, proving~\eqref{eq:rem}.
\end{proof}

\section{Coefficient asymptotics}\label{sec:saddle}
\subsection{The linear contribution}
For $\operatorname{Re} u<1$ the beta integral gives
\begin{equation}\label{eq:phi}
 \Phi_u(X)=X\int_0^1 v^{-u}e^{(1-v)X}\,\mathrm{d} v
 =\frac{Xe^X}{1-u}
    +X\int_0^1v^{-u}\big(e^{(1-v)X}-e^X\big)\,\mathrm{d} v .
\end{equation}
The last expression extends meromorphically to $\operatorname{Re} u<2$. For $\operatorname{Re} X>0$ one also has
\begin{equation}\label{eq:gamma}
 \Phi_u(X)=\Gamma(1-u)X^ue^X
       -\int_0^\infty e^{-t}(1+t/X)^{-u}\,\mathrm{d} t .
\end{equation}
This follows by splitting the gamma integral for positive real $X$ and continuing analytically. The last integral is bounded uniformly for $u$ near one and $\operatorname{Re} X>0$.

Put $T_0=1-w$ and restrict to a fixed small sector about the positive real direction of $T_0$. Since $\alpha,\beta=f(z)e^{\pm\mathrm{i}\pi T_0}$, substituting~\eqref{eq:gamma} into~\eqref{eq:HL} and using the reflection formula gives
\[
 H_L=f(z)\widehat U(z)
 \left(\frac{(u f(z))^u\exp(-u\pi w\cot(\pi w))}{w\Gamma(1+u)}+O(1)\right).
\]
Here the sine in the reflection formula comes from $\exp(\pm\mathrm{i}\pi u(T_0+w))$. All branches are continued from positive real values near the saddle. By~\eqref{eq:initial}, $f\widehat U\sim1/(\pi T_0^2)$. Since $f(z)=T_0^{-1}(1+O(T_0))$ and $-\pi w\cot(\pi w)=T_0^{-1}-1+O(T_0)$, we obtain
\begin{equation}\label{eq:sing}
 H_L(w,u)=\frac{u^u e^{-u}}{\pi\Gamma(1+u)}\,
 T_0^{-2-u}e^{u/T_0}(1+O(|T_0|)).
\end{equation}

\begin{proposition}\label{prop:saddle}
For $N=2g-1$, put $d_0=N^{-1/2}$ and define
\[
 M_N(u)=\frac{u^{u/2-3/4}e^{-u/2}}{\pi^{3/2}\Gamma(1+u)}
       N^{1/4+u/2}\exp(2\sqrt{Nu}).
\]
Uniformly on a fixed complex disk about one,
\begin{equation}\label{eq:main}
 [w^N]H_L(w,u)=M_N(u)(1+O(\sqrt{d_0})).
\end{equation}
On the smaller disk $|u-1|\le\sqrt{d_0}$ one has
\begin{equation}\label{eq:smallrem}
 \left|\frac{[w^N]H_R(w,u)}{M_N(u)}\right|
     \le C d_0^{5/4}\log(2/d_0).
\end{equation}
\end{proposition}
\begin{proof}
First take $|u-1|=\epsilon_0$ for a sufficiently small fixed $\epsilon_0$. Put $a=\sqrt u$ near $1$ and parameterize the Cauchy circle by $w=(1-ad_0)e^{\mathrm{i}\theta}$. On $|\theta|\le\eta d_0$, with $\epsilon_0\ll\eta\ll1$, formula~\eqref{eq:sing} holds uniformly. With $\log w=\log(1-ad_0)+\mathrm{i}\theta$, set
$F(\theta)=u/(1-w)-N\log w$. Direct differentiation gives
\[
 F'(0)=-\frac{\mathrm{i} a}{d_0},\qquad
 F''(0)=-\frac{2}{a d_0^3}+O(d_0^{-2}),\qquad
 \sup_{|\theta|\le\eta d_0}|F'''(\theta)|=O(d_0^{-4}).
\]
The last estimate follows from $|1-w|\asymp d_0$ on this arc.
Substituting $\theta=d_0^{3/2}x$ in Taylor's formula gives
\begin{align*}
 \frac{u}{1-w}-N\log w
   &=\frac{2a}{d_0}+\frac{a^2}{2}-\frac{x^2}{a}
        +O\big(\sqrt{d_0}(1+|x|^3)\big),\\
 \frac{(1-w)^{-2-u}}{(ad_0)^{-2-u}}
   &=1+O(\sqrt{d_0}|x|).
\end{align*}
Since $\sqrt{d_0}|x|^3\le\eta x^2$, the quadratic term absorbs the cubic error for small $\eta$. Using $|e^z-1|\le |z|e^{|z|}$ leaves an integrable polynomial times a Gaussian and a relative error $O(\sqrt{d_0})$. The Gaussian integral equals $\sqrt{\pi a}$.

The opposite arc contributes equally by oddness and odd $N$. On the complement of the two arcs the angular distance to the real axis is at least $\eta d_0/2$. With $\rho=|1-ad_0|$, Lemma~\ref{lem:angle} at $S=1$ gives
\[
 |f(z)|e^{\pi|\sin(\arg w)|}\le(1-c_\eta)f(2\pi\rho).
\]
Indeed $1-\rho=(\operatorname{Re} a)d_0+O(d_0^2)$. Summing~\eqref{eq:linear} as in Proposition~\ref{prop:rem}, including the Cauchy factor, gives up to polynomial factors an upper bound
\[
 \exp\left(\frac{\operatorname{Re} a+(1-c_\eta)|a|^2/\operatorname{Re} a}{d_0}+O(1)\right).
\]
Shrinking $\epsilon_0$ makes the coefficient of $1/d_0$ strictly smaller than $2\operatorname{Re} a$. Each local arc contributes the same leading term. Since
$\mathrm dw/w=\mathrm{i}\,\mathrm{d}\theta$, their combined leading term is
\[
 \frac{d_0^{3/2}\sqrt{\pi a}}{\pi}
 \frac{u^u e^{-u}}{\pi\Gamma(1+u)}
 (ad_0)^{-2-u}\exp\left(\frac{2a}{d_0}+\frac{a^2}{2}\right)
 =M_N(u).
\]
This proves~\eqref{eq:main} on the boundary of the disk. The relative error is holomorphic on the disk because $M_N$ is nonzero there and the singularity at $u=1$ is removable. The maximum modulus principle gives the same estimate throughout the disk.

Finally, on $|u-1|=\sqrt{d_0}$ one has $E_N(|u|)/|M_N(u)|=O(1)$ since $\sqrt{|u|}-\operatorname{Re}\sqrt u$ and $|u|-\operatorname{Re} u$ are $O(d_0)$. Apply~\eqref{eq:rem} there, with $\delta\asymp d_0$, and use removability at $u=1$ and the maximum modulus principle. The exponent is $1+\nu-1/2=5/4$.
\end{proof}

\subsection{Moments and fixed indices}
By definition, $[w^N]H=(2\pi)^N P_g(u)/(N-1)!$. At $u=1$, Proposition~\ref{prop:saddle} gives the second equivalent in~\eqref{eq:fixed}. Cauchy's estimates on the fixed disk in~\eqref{eq:main} show that the first two derivatives of the relative error are $O(\sqrt{d_0})$ at $1$. On the shrinking disk of~\eqref{eq:smallrem} two derivatives cost $O(d_0^{-1})$, so their contribution is still $o(1)$. With $D=u\partial_u$ this gives
\[
 \left.D^j\log P_g(u)\right|_{u=1}=\left.D^j\log M_N(u)\right|_{u=1}+o(1)
 \qquad(j=1,2),
\]
where the two left sides are $\mathbb{E} K_g$ and $\operatorname{Var}(K_g)$, respectively. In the logarithm of $M_N$ the term $2\sqrt{Nu}$ contributes $h$ and $h/2$, respectively. The power of $N$ contributes $\tfrac12\log N$ to both. Applying $D$ and $D^2$ to
\[
 (u/2-3/4)\log u-u/2-\log\Gamma(1+u)
\]
and using $(\log\Gamma)'(2)=1-\gamma$, $(\log\Gamma)''(2)=\pi^2/6-1$ proves~\eqref{eq:mean} and~\eqref{eq:variance}.

For fixed $k$, only $m\le k+1$ enters $[u^k]H$ in~\eqref{eq:sum}. In the linear part the highest pole at $w=1$ comes from $m=k+1$. Since $(-1)^{m-1}\sin(m\pi w)/\sin(\pi w)\to m$, its leading term is $(1-w)^{-k-2}/(\pi k!)$. The pole at $-1$ follows by oddness. The remaining linear principal parts contribute $O_k(N^k)$, since these finitely many meromorphic functions have no other poles on the closed unit disk.

For each fixed $m$, near $w=1$ inside the disk,
\[
 |f(zS)|\le\frac{C}{|1-w|+1-S},\qquad
 |\widehat U(zx)|\le\frac{Cx}{|1-w|+1-x}.
\]
These follow from the simple poles and $\operatorname{Re}(1-w)>0$. In~\eqref{eq:simplex} reserve one factor $f(zS_i)$ for each $i<n$ and use $x_i\le S_i(1-S_{i-1})$ as before. There remain at most $m-n+2$ factors, including the outer $f$. Since $n\ge2$ in $H_R$, we obtain
\[
 |[u^k]H_R(w,u)|\le C_k|1-w|^{-k-1}\log(2/|1-w|).
\]
The reflected bound holds at $-1$, and the integrals are bounded elsewhere on the closed disk away from these two points. On $|w|=1-1/N$ this gives a coefficient bound $O_k(N^k\log N)$ for $k\ge1$, while $k=0$ has no nonlinear contribution. Therefore
\[
 \frac{(2\pi)^N c_{g,k}}{(N-1)!}
   \sim\frac{2N^{k+1}}{\pi\,k!(k+1)!}.
\]
Dividing by the case $k=0$ proves the first equivalent in~\eqref{eq:fixed}.

\section{Local convergence and prime steps}\label{sec:fourier}
\subsection{Fourier inversion}
We complete the proof of Theorem~\ref{thm:local}. Put $\chi_g(\phi)=P_g(e^{\mathrm{i}\phi})/P_g(1)$. On $|u|=1$ use~\eqref{eq:rem} if $|u-1|\ge\sqrt{d_0}$ and~\eqref{eq:smallrem} otherwise. Since $|M_N(u)|\le C M_N(1)$ on the latter arc, we obtain
\begin{equation}\label{eq:unit}
 \sup_{|u|=1}\frac{|[w^N]H_R(w,u)|}{M_N(1)}
       =O(d_0^{5/4}\log(2/d_0))=o(1/s).
\end{equation}
For a small fixed $\phi_0>0$,~\eqref{eq:main} bounds the normalized linear term by $C e^{-c\phi^2/d_0}$ when $|\phi|\le\phi_0$, using $\operatorname{Re}\sqrt{e^{\mathrm{i}\phi}}=\cos(\phi/2)$ and $N^{(\cos\phi-1)/2}\le1$.

\begin{lemma}\label{lem:far}
There exist $c,C>0$ such that for $\phi_0\le|\phi|\le\pi$,
\[
 |[w^N]H_L(w,e^{\mathrm{i}\phi})|\le C M_N(1)e^{-c/d_0}.
\]
\end{lemma}
\begin{proof}
Take $|w|=1-d_0$. Outside arcs of angular width $L_0d_0$ on either side of the real axis, use~\eqref{eq:angle} and~\eqref{eq:linear} as in Proposition~\ref{prop:saddle}. On the positive arc write $w=(1-d_0)e^{\mathrm{i}\theta}$. For either $\xi=\alpha$ or $\beta$ and $u=e^{\mathrm{i}\phi}$ one has
\[
 \operatorname{Re}(u\xi)\le \frac1{d_0}\sup_{v\in\mathbb{R}}\operatorname{Re}
      \frac{e^{\mathrm{i}\phi}}{1-\mathrm{i} v}+O(1)
    =\frac{1+\cos\phi}{2d_0}+O(1).
\]
Here $\xi=(d_0-\mathrm{i}\theta)^{-1}+O(1)$, and $(1-\mathrm{i} v)^{-1}$ traces a circle of radius $1/2$ centered at $1/2$. Since $|1-u|$ is bounded below,~\eqref{eq:phi} gives
\[
 |\Phi_u(X)|\le C(|X|+|X|^2)e^{\max(0,\operatorname{Re} X)} .
\]
In~\eqref{eq:HL} the Cauchy factor costs $\exp(1/d_0+O(1))$. Thus the exponent stays strictly below $2/d_0$ by a fixed multiple of $1/d_0$. The negative arc is identical by oddness.
\end{proof}

For fixed $t\in\mathbb{R}$, put $\phi=t/s$. The exponential term in~\eqref{eq:main} satisfies
\[
 2h(e^{\mathrm{i}\phi/2}-1)-\mathrm{i} h\phi
   =-h\phi^2/4+O(h|\phi|^3)\longrightarrow-t^2/2 .
\]
All remaining factors in the ratio tend to one since $\log N/s\to0$. Hence $e^{-\mathrm{i} ht/s}\chi_g(t/s)\to e^{-t^2/2}$. The moment formulas give $(\mu_g-h)/s\to0$ and $\sigma_g/s\to1$, proving the asserted central limit theorem.

Extend the centered characteristic function on $[-\pi s,\pi s]$ by zero. Its linear part on $|t|\le\phi_0s$ is dominated by $C e^{-ct^2}$. The integral over the outer region tends to zero by Lemma~\ref{lem:far}, and the nonlinear term has $L^1$ norm $o(1)$ by~\eqref{eq:unit}. We therefore have convergence in $L^1(\mathbb{R})$. The difference of the lattice and Gaussian inversion integrals is bounded uniformly in $k$ by this $L^1$ error divided by $2\pi$. This proves~\eqref{eq:llt} and completes Theorem~\ref{thm:local}.

\subsection{The two maxima}
\begin{proof}[Proof of Corollary~\ref{cor:prime}]
Take an integer nearest to $h$. By~\eqref{eq:llt} the maximum satisfies $\max_k c_{g,k}\sim P_g(1)/(\sqrt{2\pi}s)$. Any maximizing index must be $h+o(\sqrt h)$ since the Gaussian is uniformly below its peak at a fixed positive standardized distance. Dividing by the maximum gives
\[
 \sup_{0\le k<g}\left|\frac{c_{g,k}}{\max_j c_{g,j}}
             -\exp(-(k-h)^2/h)\right|\longrightarrow0.
\]
A nearest prime to $h$ is at most $2h$ by comparison with the prime $2$. Hence it lies in $[0,g-1]$ for large $g$. Taking the maximum over primes gives~\eqref{eq:prime} with an additive error. For any odd prime $p$, the genus $g=(p^2+1)/2$ has $h=p$. Along these genera even the single term at $p$ is asymptotic to the unrestricted maximum. This proves the upper limit.

Put $J(x)=\Delta(x)^2/x$. On a prime gap $[p,q]$ it increases up to the midpoint and decreases thereafter. With $a=q-p$ its maximum is
\[
 J((p+q)/2)=\frac{a^2}{4p+2a}.
\]
Since $|J'|\le3$ on each smooth piece for $x\ge2$, the mesh $h_{g+1}-h_g=2/(h_{g+1}+h_g)\to0$ makes the discrete and continuous upper limits equal. If $L_*<\infty$ then $a/p\to0$ and the upper limit is $L_*^2/4$. If $L_*=\infty$ take a subsequence with $a/\sqrt p\to\infty$, along which $4p/a^2+2/a\to0$. Apply~\eqref{eq:prime} in both cases.
\end{proof}

\section{Examples and finite checks}\label{sec:examples}
\subsection{Two positive Hodge derivative orders}
For $g=5$, $n=r=0$, $\ell=2$, and $\boldsymbol{\beta}=(1,1)$ one obtains
\[
 H_{\boldsymbol{\beta}}=\frac1{16384}\begin{pmatrix}143&224\\224&143\end{pmatrix},
 \qquad \det H_{\boldsymbol{\beta}}=-\frac{29727}{268435456}.
\]
The diagonal and off-diagonal entries are the pairings of $\Theta_{5,0}$ with $\lambda_1\lambda_3$ and $\lambda_2^2$. Mumford's identity $2\lambda_4-2\lambda_1\lambda_3+\lambda_2^2=0$ gives a check, since twice the diagonal minus the off-diagonal is $62/16384=2H_{5,0}$ by~\eqref{eq:endpoint}.

For the mixed calculations write $I(D,A,J)$ for~\eqref{eq:I}, with each list labeled, and let $s$ denote the length of $A$. To remove a $\kappa$ insertion, use
\[
 I(D,(a,A),J)=\sum_{S\subseteq\{1,\ldots,s\}}
 (-1)^{\#S} I\left(\left(D,a+\sum_{i\in S}A_i\right),A_{S^c},J\right).
\]
The new descendant is at an additional marking. Indeed the projection formula introduces $\psi_{n+1}^{a+1}$, one power of which converts the pulled-back Norbury class to $\Theta_{g,n+1}$. Expanding each $\pi^*\kappa_j=\kappa_j-\psi_{n+1}^j$ gives the sum. Newton's identities express the Hodge factors in the power sums $l!\operatorname{ch}_l(\mathbb{E})$. Apply Mumford's formula to one power sum at a time, distributing the remaining ones between the components on each separating boundary. The resulting pure descendants are evaluated by~\cite[Eq.~(88)]{GNYZ} with the normalization in their Eq.~(6).

We checked~\eqref{eq:hessian} for $3\le g\le11$, $0\le n\le3$, $r=4$, $\ell=6$, and for $3\le g\le15$, $n=r=0$, $\ell=g$. We enumerated derivative orders up to permutations within each family. In each of the $4038+272$ cases the leading principal minors $\Delta_j$ satisfied $(-1)^{j-1}\Delta_j>0$ in rational arithmetic. Thus the pivots have signs $+,-,\ldots,-$.

\subsection{The one-point recurrence}
The first three polynomials obtained from~\eqref{eq:tri} are
\[
 P_1(u)=\frac18,\qquad P_2(u)=\frac{2+3u}{128},\qquad
 P_3(u)=\frac{8+22u+15u^2}{1024}.
\]
For example, $p_1(v)=v-1$ and $p_2(v)=v^2-3v/2+1/2$. In genus three the three right-hand sums of~\eqref{eq:tri}, before multiplication by the common factorial factor, are $(8,14,-14)/1024$. Inverting this triangular system recovers the displayed $P_3$.

For the computation set $z=4x$, $A_j(x)=\sin(2jx)\tan x$ and
$B_j(x)=2b_{m,j}(4x)$ at fixed $m$. Then
\[
 B_{m-1}=f(4x)\frac{A_m(x)}{2x},\qquad
 B_{j-1}=f(4x)\left(-B_j+\frac{A_j*B_j}{x}\right).
\]
In exponential generating functions the $n$th derivative at zero of
$(A*B)/x$ is
$(n+1)^{-1}\sum_{i=0}^n A^{(i)}(0)B^{(n-i)}(0)$.
For $n=2g-1$ the $n$th derivative of $f(4x)B_0(x)$ at zero is
$2m!\,n4^n\sum_{k=0}^{m-1}p_{m-1,k}c_{g,k}$ by~\eqref{eq:tri}.
Using rational arithmetic through degree $143$ gives all $2628$ entries
for $g\le72$. The additional equations $g<m\le72$, which do not enter
the triangular inversion, hold exactly. For $g\le13$ all $91$ entries agree with the independent mixed calculation above. The table gives rounded values. Here $k_*$ is the leftmost mode and $p_*$ is a maximizing prime.
\begin{center}
\setlength{\tabcolsep}{8pt}
\begin{tabular}{rrrrrrr}
\hline
$g$ & $\sqrt{2g-1}$ & $\mu_g$ & $\sigma_g^2$ & $k_*$ & $p_*$ & $R_g$\\\hline
3 &2.236&1.156&0.487&1&2&0.6818\\
5 &3.000&2.116&0.967&2&2&1.0000\\
10 &4.359&3.898&1.994&4&3&0.8665\\
20 &6.245&6.273&3.440&6&7&0.8948\\
40 &8.888&9.406&5.304&9&11&0.7466\\
72 &11.958&12.876&7.288&13&13&1.0000\\\hline
\end{tabular}
\end{center}
At $g=72$ the exact total mass is approximately $0.7731$ times the leading equivalent in~\eqref{eq:fixed}. The logarithmic correction to the mean is still significant on this range. The finite checks test the normalizations and the two recursions. The limiting assertions rely on the uniform estimates above.

\phantomsection

\Addresses

\addcontentsline{toc}{section}{\refname}
\begin{thebibliography}{99}
\small
\setlength{\itemsep}{.22em plus .05em minus .06em}

\bibitem{BH}
P.~Br\"and\'en and J.~Huh,
\emph{Lorentzian polynomials},
Ann. of Math. (2) \textbf{192} (2020), 821--891, \href{https://arxiv.org/abs/1902.03719v8}{arXiv:1902.03719v8}.

\bibitem{B}
A.~Buryak,
\emph{Dubrovin--Zhang hierarchy for the Hodge integrals},
\href{https://arxiv.org/abs/1308.5716v4}{arXiv:1308.5716v4}.

\bibitem{BR}
A.~Buryak and P.~Rossi,
\emph{Simple Lax description of the ILW hierarchy},
SIGMA \textbf{14} (2018), Paper No.~120, 7 pp., \href{https://arxiv.org/abs/1809.00271v3}{arXiv:1809.00271v3}.

\bibitem{CGG}
N.~K.~Chidambaram, E.~Garcia-Failde and A.~Giacchetto,
\emph{Relations on $\overline{\mathcal{M}}_{g,n}$ and the negative $r$-spin Witten conjecture},
Invent. Math. \textbf{241} (2025), 929--997, \href{https://arxiv.org/abs/2205.15621v3}{arXiv:2205.15621v3}.

\bibitem{Cor}
M.~Cornalba,
\emph{Moduli of curves and theta-characteristics},
in \emph{Lectures on Riemann Surfaces} (Trieste, 1987),
World Scientific, 1989, 560--589.

\bibitem{DYZ}
B.~Dubrovin, D.~Yang and D.~Zagier,
\emph{On tau-functions for the KdV hierarchy},
\href{https://arxiv.org/abs/1812.08488}{arXiv:1812.08488}.

\bibitem{FPH}
C.~Faber and R.~Pandharipande,
\emph{Hodge integrals and Gromov--Witten theory},
Invent. Math. \textbf{139} (2000), 173--199.

\bibitem{FP}
C.~Faber and R.~Pandharipande,
\emph{Relative maps and tautological classes},
\href{https://arxiv.org/abs/math/0304485}{arXiv:math/0304485}.

\bibitem{GNYZ}
J.~Guo, P.~Norbury, D.~Yang and D.~Zagier,
\emph{Combinatorics and large genus asymptotics of the Br\'ezin--Gross--Witten numbers},
\href{https://arxiv.org/abs/2412.20388}{arXiv:2412.20388}.

\bibitem{H}
B.~Hashemi,
\emph{Lorentzian polynomials from tautological intersections on moduli spaces of curves},
\href{https://arxiv.org/abs/2612.26722v1}{arXiv:2612.26722v1}.

\bibitem{Hu}
J.~Hu,
\emph{On the kernels of Lefschetz operators},
\href{https://arxiv.org/abs/2610.12091v1}{arXiv:2610.12091v1}.

\bibitem{Keel}
S.~Keel,
\emph{Basepoint freeness for nef and big line bundles in positive characteristic},
Ann. of Math. (2) \textbf{149} (1999), 253--286.

\bibitem{Kon}
M.~Kontsevich,
\emph{Intersection theory on the moduli space of curves and the matrix Airy function},
Comm. Math. Phys. \textbf{147} (1992), 1--23.

\bibitem{LiZ}
E.~Li and W.~Zheng,
\emph{Hodge--Riemann relations for nef bundles},
\href{https://arxiv.org/abs/2610.37650v3}{arXiv:2610.37650v3}.

\bibitem{LX}
K.~Liu and H.~Xu,
\emph{Balancing tautological intersection numbers}, \href{https://arxiv.org/abs/2610.39462v1}{arXiv:2610.39462v1}.

\bibitem{LuZ}
Q.~Lu and W.~Zheng,
\emph{Hodge--Riemann polynomials},
\href{https://arxiv.org/abs/2506.16992v7}{arXiv:2506.16992v7}.

\bibitem{Mum}
D.~Mumford,
\emph{Towards an enumerative geometry of the moduli space of curves},
in \emph{Arithmetic and Geometry}, Vol.~II, Progr. Math. \textbf{36},
Birkh\"auser, 1983, 271--328.

\bibitem{N}
P.~Norbury,
\emph{A new cohomology class on the moduli space of curves},
\href{https://arxiv.org/abs/1712.03662v4}{arXiv:1712.03662v4}.

\bibitem{P}
P.~Norbury,
\emph{Gromov--Witten invariants of $\mathbb{P}^1$ coupled to a KdV tau function},
\href{https://arxiv.org/abs/1812.04221v2}{arXiv:1812.04221v2}.

\bibitem{Stacks}
The Stacks Project Authors,
\emph{The Stacks Project}, Existence of finite covers by schemes,
\href{https://stacks.math.columbia.edu/tag/04V1}{Tag 04V1}.

\bibitem{Schneider}
R.~Schneider,
\emph{Convex Bodies: The Brunn--Minkowski Theory},
2nd expanded ed., Encyclopedia of Mathematics and its Applications \textbf{151},
Cambridge University Press, 2014.

\bibitem{Laz}
R.~Lazarsfeld,
\emph{Positivity in Algebraic Geometry I},
Ergebnisse der Mathematik und ihrer Grenzgebiete (3) \textbf{48}, Springer, 2004.

\bibitem{HK}
J.~Huh and E.~Katz,
\emph{Log-concavity of characteristic polynomials and the Bergman fan of matroids},
Math. Ann. \textbf{354} (2012), 1103--1116.

\bibitem{AHK}
K.~Adiprasito, J.~Huh and E.~Katz,
\emph{Hodge theory for combinatorial geometries},
Ann. of Math. (2) \textbf{188} (2018), 381--452.

\bibitem{Gur}
L.~Gurvits,
\emph{On multivariate Newton-like inequalities},
in \emph{Advances in Combinatorial Mathematics}, Springer, 2009, 61--78.

\bibitem{AOV}
N.~Anari, S.~Oveis Gharan and C.~Vinzant,
\emph{Log-concave polynomials I: Entropy and a deterministic approximation algorithm for counting bases of matroids},
\href{https://arxiv.org/abs/1807.00929}{arXiv:1807.00929}.

\end{thebibliography}
\end{document}